\documentclass[11pt]{amsart}

\usepackage[margin=1.15in]{geometry}
\usepackage{amsmath,amssymb,amsthm,mathtools}
\usepackage{microtype,flafter}
\usepackage{tikz}
\usepackage[hidelinks]{hyperref}
\hypersetup{pdftitle={Singularity of random regular graphs},pdfauthor={Yuhao Lei}}

\newtheorem{theorem}{Theorem}[section]
\newtheorem{proposition}[theorem]{Proposition}
\newtheorem{lemma}[theorem]{Lemma}
\theoremstyle{remark}
\newtheorem{remark}[theorem]{Remark}
\numberwithin{equation}{section}
\newcommand{\E}{\mathbb E}
\newcommand{\Pp}{\mathbb P}
\newcommand{\Fp}{\mathbb F_p}
\newcommand{\KL}{D_{\mathrm{KL}}}
\DeclareMathOperator{\supp}{supp}

\title{Singularity of random regular graphs}
\author{Yuhao Lei}
\address{Department of Mathematical Sciences, Carnegie Mellon University, Pittsburgh, PA 15213,~USA}
\email{yuhaolei@andrew.cmu.edu}
\date{}

\begin{document}
\raggedbottom

\begin{abstract}
Let $A$ be the adjacency matrix of a uniformly random simple
$d$-regular graph on $[n]$, with $d\ge3$ fixed.
We prove that $\Pp(\det A=0)$ has a full asymptotic expansion
in powers of $1/n$. Pairs of equal columns give the leading term
\[
 \frac{d!}{2}\left(1-\frac1d\right)^d n^{2-d}.
\]
\end{abstract}
\maketitle

\section{Introduction}\label{sec:1}

Let $A=A_{n,d}$ be the adjacency matrix of a uniformly random simple
$d$-regular graph on $[n]$. Throughout, $d\ge3$ is fixed and $n$ tends
to infinity with $nd$ even. Two vertices with the same open neighborhood
are called \emph{twins}. Write $A_i$ for column $i$ of $A$. If $i$ and
$j$ are twins, then $A_i=A_j$ and $\mathbf e_i-\mathbf e_j$ lies in the kernel.
Let $\mathcal T$ be the event that the graph has twins.

In a random cubic graph without twins, the most likely cause of
singularity is a relation among four columns that, after relabeling,
takes the form $A_1+A_2=A_3+A_4$.
The four vertices can span a cycle or no edges at all
(Figure~\ref{fig:four}). To distinguish these configurations from
dependencies involving more columns, put
\[
 \ell(A)=\min\{|\supp x|:x\in\mathbb R^n\setminus\{0\},\ Ax=0\},
\]
with $\ell(A)=\infty$ when $A$ is nonsingular.

\begin{theorem}\label{thm:1.1}
For every fixed integer $L\ge1$,
\[
 \Pp\{L<\ell(A)<\infty\}
   =O_{d,L}\big(n^{-\lceil(L+1)(d-2)/2\rceil}\big).
\]
\end{theorem}

The restriction is on the \emph{shortest} relation. For $L\ge2$
the event excludes graphs with twins even if the kernel also contains
a vector of full support.

\begin{theorem}\label{thm:1.2}
For each fixed $d\ge3$,
\begin{align}
 \Pp(\det A=0)&=(a_d+o(1))n^{2-d},
 & a_d&=\frac{d!}{2}\left(\frac{d-1}{d}\right)^d,\label{eq:1.1}\\
 \Pp(\det A=0,\ \mathcal T^c)&=(b_d+o(1))n^{4-2d},\label{eq:1.2}
\end{align}
where
\begin{equation}\label{eq:1.3}
 b_d=\frac{a_d^2}{2}\left[
 \binom{2d}{d}-2+
 \frac{2d^2}{(d-1)^2}\left(\binom{2d-4}{d-2}-1\right)
 \right].
\end{equation}
In particular, $a_3=8/9$ and $b_3=80/9$.
\end{theorem}

The two terms in brackets in~\eqref{eq:1.3} correspond to the empty
graph and the cycle on the support of a four-column relation.
For larger even supports, a rank test takes the place of the
classification in Figure~\ref{fig:four}.

\begin{theorem}\label{thm:1.3}
For every fixed even integer $h\ge2$ there is a positive rational
constant $\kappa_{d,h}$ such that
\[
 \Pp\{\ell(A)=h\}\sim\Pp\{h-1<\ell(A)<\infty\}
       \sim\kappa_{d,h}n^{-h(d-2)/2}.
\]
\end{theorem}

The exponent in Theorem~\ref{thm:1.1} is therefore sharp for every
odd $L$, with $\kappa_{d,2}=a_d$ and $\kappa_{d,4}=b_d$ in the first
two cases. Two vertex-disjoint twin pairs affect the second
coefficient of the singularity probability only when $d=3$.

\begin{theorem}\label{thm:1.4}
There are rational numbers $c_j(d)$, $j\ge d-2$, such that for
every fixed integer $H\ge d-2$,
\begin{equation}\label{eq:1.4}
 \Pp(\det A=0)=\sum_{j=d-2}^{H}c_j(d)n^{-j}
                    +O_{d,H}(n^{-H-1}).
\end{equation}
To compute these coefficients it suffices to enumerate the edge
patterns incident to sets of at most $\lfloor 2H/(d-2)\rfloor$
vertices and apply the recursion in Appendix~\ref{sub:ratios}. The first two are
\[
 c_{d-2}(d)=a_d,\qquad
 c_{d-1}(d)=
 \begin{cases}
 976/81,&d=3,\\
 \tfrac12(d-1)(d+2)a_d,&d\ge4.
 \end{cases}
\]
\end{theorem}

For $d=3$, counting twin pairs with multiplicity gives $40/9$ at
order $n^{-2}$. Correcting for the double count of graphs with two
disjoint twin pairs subtracts $104/81$, leaving $256/81$ from graphs
with twins. The remaining $80/9$ comes from
graphs without twins whose shortest relation uses four columns.

For matrices of independent uniform signs, Kahn, Koml\'os and
Szemer\'edi~\cite{KKS95} suggested that minimal relations
of length four give the next term in the singularity probability
after the contribution of pairs of rows or columns that agree up to sign. Arratia and DeSalvo~\cite{AD13} obtained a lower bound
expansion by counting short relations. For $A_{n,d}$,
Theorem~\ref{thm:1.1} bounds the probability of singularity with no
relation up to the cutoff in Theorem~\ref{thm:1.4} by $O_{d,H}(n^{-H-1})$.

\subsection{Background}
Costello and Vu~\cite{CV08} asked for which degrees
$A_{n,d}$ is nonsingular with probability tending to one. They
conjectured that this holds for $3\le d\le n-4$, in particular for
every fixed $d\ge3$ (see also Vu~\cite[Conjecture~8.4]{Vu}).
Frieze~\cite[Problem~P7]{Frieze} asked the related question for
symmetric zero-one matrices with prescribed constant row sums, without
explicitly requiring zero diagonal.

When $n$ is even, M\'esz\'aros~\cite{Meszaros} proved asymptotic
nonsingularity for the sum of the adjacency matrices of $d$ independent
uniform perfect matchings. The result carries over to the uniform
simple graph by conditioning on simplicity and applying the contiguity
theorems of Janson~\cite{Jan95} and Molloy, Robalewska, Robinson and
Wormald~\cite{MRRW97}. Nguyen and Wood~\cite{NW}
gave another proof for even $n$ via the cokernel distribution in the
matching model.

For all admissible $n$, Huang's estimate in the pairing model~\cite{Huang}
gives, after conditioning on simplicity,
\[
 \Pp(\det A=0)=O(n^{-\delta_d}),\qquad
 \delta_d=\min\left\{\frac18,\frac{d-2}{5d-6}\right\}.
\]
Huang also pointed out the lower bound of order $n^{2-d}$ from a copy
of $K_{2,d}$. The two vertices on its smaller side have used all their
edges, so they are twins. Vu~\cite{Vu21} asked for the
sharp exponent in the singularity probability for fixed $d$.
Theorem~\ref{thm:1.2} gives the exponent $d-2$ and the leading
constant $a_d$. For random regular digraphs, Nguyen and
Pan~\cite{NP24} predicted the same order $n^{2-d}$, with equal rows
or equal columns accounting for the leading term.

For an $n\times n$ matrix of independent uniform signs,
Tikhomirov~\cite{Tik20} proved that the singularity probability is
$(1/2+o(1))^n$. Hu, Song and Wu~\cite{HSW26}
sharpened this to $(2+o(1))n^2 2^{-n}$.

For symmetric random sign matrices, Costello, Tao and
Vu~\cite{CTV06} proved asymptotic nonsingularity, and
Campos, Jenssen, Michelen and Sahasrabudhe~\cite{CJMS25}
obtained an exponential upper bound on the singularity
probability.

Litvak and Tikhomirov~\cite{LT22} showed that for independent
Bernoulli$(\theta)$ entries the singularity probability is asymptotic
to the probability of a zero row or column whenever
$C\log n/n\le\theta\le C^{-1}$ for a sufficiently large absolute
constant $C$. For fixed $0<\theta<1/2$, Jain, Sah and
Sawhney~\cite{JSS21} identified the next term after $2n(1-\theta)^n$.
Pairs of equal rows or columns contribute
$n(n-1)(\theta^2+(1-\theta)^2)^n$. Since every column of $A_{n,d}$
has sum $d$, the shortest possible relation here is $A_i-A_j=0$.

\subsection{The boundary of an erased matching}
Lemma~\ref{lem:2.1} bounds the contribution of each fixed support
size. The counts in Section~\ref{sec:2} and Appendix~\ref{sec:local}
can thus stop at a fixed cutoff once we prove that, for any prescribed
$D$, some $L=L(d,D)$ makes the remaining probability smaller than
$n^{-D}$. This is Proposition~\ref{prop:2.2}.

Suppose that $\Pp\{L<\ell(A)<\infty\}\ge n^{-D}$ along a subsequence,
with $L$ as in Proposition~\ref{prop:2.2}.
Once $d$ and $L$ are fixed, we choose a single prime $p$. A primitive
integral null vector remains nonzero modulo $p$ and solves the equations
modulo every power of $p$. We use $J=\lceil(\log n)^2\rceil$ digits.

Mark a small uniform subset of the edges and condition on their
forming an induced matching. Erase those edges and call their $r$
endpoints \emph{terminals}. Write $B$ for the remaining adjacency matrix.
At a terminal $i$ the remaining neighbors contribute the source
$f_i=(Bz)_i$. The missing contribution is $-f_i$. Restoring the edge
$ij$ therefore requires $(z_i,-f_i)=(-f_j,z_j)$. The equations off the terminals
determine which boundary data are possible. Before conditioning on
singularity, the matching that must fit these data is uniform.

To see where a quadratic form enters, consider just two digits.
If $x\bmod p$ lifts to a solution $z$ of $Az\equiv0\pmod{p^2}$,
write $x=z+pw$ with $z,w\in\mathbb Z^n$. Symmetry gives
\[
 x^\top Ax=z^\top Az+2p w^\top Az+p^2w^\top Aw\equiv0\pmod{p^2}.
\]
Thus any representative of the first digit must pass a quadratic test.
For the boundary relation a similar test works at
every digit. The difference between two choices of the next digit
defines a quadratic form on the reduction of the relation modulo $p$.
The form vanishes at every point that lifts through both choices
for the same matching.

For each prefix we single out a short list of possible next digits.
If the unlisted digits have total conditional probability $b_0$,
their combined contribution to the next expected count of compatible
reductions is at most $b_0/p$ times the current count, up to an
additive error (Sections~\ref{sec:3} and~\ref{sec:4}).
On a good code, a relation admitting a compatible point with typical
first-digit boundary pairs can use only $O(\log n)$ unlisted digits
outside an event of probability $o(n^{-D})$. The logarithm of the
number of remaining relations is $O(r^2\log n)$. This bounds the
entropy even after conditioning on the event retained in
Section~\ref{sec:5}.

Now delete a uniformly chosen terminal, making its $d-1$ neighbors
terminals in its place. We repeat this operation many more than $r^2$
times. If the deleted vertex has value $-t$, its neighbors each receive
source $t$. The sum of their values equals the source at the deleted
vertex. After a diagonal perturbation this identity gives a sum of
columns of the new boundary matrix. Conditioning biases the choice of
neighbors. By the chain rule the total cost is $O(\log n)$ in relative entropy.

Consider a fresh column observed on a small principal block.
If its conditional entropy is low, the Fourier bound of
Section~\ref{sec:5} forces either a gain in entropy under addition or
dependence among the summands (Section~\ref{sec:6}). The latter
subtracts from the gain in Section~\ref{sec:7}. It also forces a drop
in the conditional entropy per position of later columns once the
diagonal is removed. We exploit this drop by
increasing the block size as vertices are deleted. With the squared
sampling scale increasing by a constant per deletion, the gain per
entry sums to at least a constant times $(\log n)^2$. The initial
entropy per entry and all errors together are $O(\log n)$
(Section~\ref{sec:8}).

\subsection*{Conventions}
We write $H$, $I$ and $\KL$ for Shannon
entropy, mutual information and relative entropy, respectively.
Conditional entropies are averaged over the conditioning variable
unless its value is specified. An event has \emph{negligible}
probability if its probability is $O_C(n^{-C})$ for every fixed $C>0$.
Subscripts on $O$ indicate allowed dependence of its implicit constant.
In particular $O_p$ refers to the fixed prime $p$.

\subsection{AI Disclosure}

The main argument of this paper was proposed by ChatGPT~Astra~6.2 and further simplified by ChatGPT~Astra~6.3. The author also used ChatGPT~Astra~6.3 to review drafts, work through and check the main argument, revise the manuscript, and prepare the illustrations and mathematical exposition.

\section{Counting short relations}\label{sec:2}

\subsection{A bound for each fixed cutoff}

In the pairing model a vertex of degree $j$ has $j$ labeled ports.
A uniform perfect matching of all ports, conditioned on simplicity,
gives the uniform simple graph with the prescribed degrees.
For bounded degrees on $n-o(n)$ vertices, all but $o(n)$ of degree $d$,
Janson's formula~\cite[Corollary~1.5]{Janson} gives
\begin{equation}\label{eq:2.1}
 \Pp(\text{the pairing is simple})=\exp\big(-(d^2-1)/4\big)+o(1).
\end{equation}
Suppose we prescribe a bounded number of edges forming
a simple graph and use up all the ports at one or both endpoints of
each prescribed edge. The remaining pairing cannot repeat any of
these edges, so~\eqref{eq:2.1} applies to it without further restrictions.

For $S\subseteq[n]$ let $N_1(S)$ consist of the vertices with exactly
one neighbor in $S$, including vertices in $S$ itself. A row indexed
by $N_1(S)$ rules out a null vector of support $S$ over any field.
Litvak, Lytova, Tikhomirov, Tomczak-Jaegermann and Youssef use
this observation to exclude sparse null vectors for random regular
digraphs~\cite{LLTTY17}.
Here it also helps count overlaps. If a row meets a union in just one
position, it meets at least one of the sets in just that position.

\begin{lemma}\label{lem:2.1}
For each fixed positive integer $h$, the expected number of $h$-sets
$S$ with $N_1(S)=\varnothing$ is $O_{d,h}(n^{-\lceil h(d-2)/2\rceil})$.
There exists $\delta=\delta(d)>0$ such that for every fixed integer
$L\ge1$,
\begin{equation}\label{eq:2.2}
 \Pp\{\exists S:\ L<|S|\le\delta n,\ |N_1(S)|<|S|/10\}
 =O_{d,L}\big(n^{-(L+1)(d-21/10)/2}\big).
\end{equation}
\end{lemma}

\begin{proof}
Fix $S$ of size $h\le\delta n$. Expose the partners of its ports,
skipping those already paired. If $S$ spans $e$ edges and has $w$
distinct exterior neighbors, there are $dh-e$ exposures. All but $w$
of them either return to $S$ or revisit an exterior neighbor. Each
such hit has conditional probability at most $C_dh/n$ for small
enough $\delta$, since at most $dh$ exterior vertices have been seen.
On a simple outcome,
\[
  2w\le dh-2e+|N_1(S)|,\qquad
  dh-e-w\ge \tfrac12(dh-|N_1(S)|).
\]
For $N_1(S)=\varnothing$ we need at least $\lceil dh/2\rceil$ hits.
Summing over the at most $2^{dh}$ choices of hit times and over $S$,
then using~\eqref{eq:2.1}, proves the first bound.

For the event in~\eqref{eq:2.2}, the analogous bound at size $h$,
up to the constant for conditioning on simplicity, is
\[
 \binom nh 2^{dh}(C_dh/n)^{h(d-1/10)/2}
 \le \big[C'_d(h/n)^{(d-21/10)/2}\big]^h .
\]
By $(1+1/h)^h\le\exp(1)$, the ratio of successive terms on the right
is at most $1/2$ after decreasing $\delta$. Summing from $h=L+1$
gives~\eqref{eq:2.2}.
\end{proof}

For the tail we may choose the cutoff after fixing the desired
precision. We prove the next proposition in Sections~\ref{sec:3}--\ref{sec:8}.

\begin{proposition}\label{prop:2.2}
Fix $D>0$. If $L\ge4$ is a fixed integer with
$(L+1)(d-21/10)/2>D+1$, then for all sufficiently large $n$,
\[
                 \Pp\{L<\ell(A)<\infty\}<n^{-D}.
\]
\end{proposition}

\begin{proof}[Proof of Theorem~\ref{thm:1.1}]
Fix $L\ge1$ and set $b=\lceil(L+1)(d-2)/2\rceil$.
Take $D=b+1$ and choose $L'>L$ as in Proposition~\ref{prop:2.2}.
Every support of a null vector has no singleton row. Applying
Lemma~\ref{lem:2.1} separately to the finitely many intervening sizes,
we get
\[
 \Pp\{L<\ell(A)<\infty\}
 \le \sum_{h=L+1}^{L'}O_{d,h}\big(n^{-\lceil h(d-2)/2\rceil}\big)
             + n^{-D}
 = O_{d,L}(n^{-b}).\qedhere
\]
\end{proof}

\subsection{From circuits to probabilities}
A \emph{circuit} is an inclusion-minimal dependent set of columns.
Let $Y_h$ count circuits of size $h$. Each circuit supports a relation
with every coefficient nonzero. Thus its support, and any union of
such supports, has no singleton row.

If $\ell(A)=h$, the excess $Y_h-1$ is at most $\binom{Y_h}{2}$.
If $\ell(A)<h$, each circuit of size $h$ can be paired with a
smaller circuit. Neither circuit in a pair contains the other, so
their union has size between $h+1$ and $2h$. Each union accounts
for boundedly many pairs when $h$ is fixed. Lemma~\ref{lem:2.1} gives
\begin{equation}\label{eq:circuits}
 0\le \E Y_h-\Pp\{\ell(A)=h\}
 \le \E\binom{Y_h}{2}+\sum_{i=1}^{h-1}\E(Y_iY_h)
 =O_{d,h}\big(n^{-\lceil(h+1)(d-2)/2\rceil}\big).
\end{equation}

\subsection{Two and four columns}

\begin{proof}[Proof of Theorem~\ref{thm:1.2}]
Every column sums to $d$, so the coefficients in any relation
sum to zero. The circuits counted by $Y_2$ are precisely the twin pairs. Twins cannot be
adjacent. Fix a pair and a set of $d$ common neighbors disjoint
from it. Each of the two vertices
can assign its ports to the neighbors in $d!$ ways, and each neighbor
provides an ordered pair of ports. A given collection of $m$ disjoint
port pairs occurs with probability $\prod_{i=1}^m(dn-2i+1)^{-1}$.
The simplicity factors cancel to first order by~\eqref{eq:2.1}, giving
\[
 \E Y_2=(1+o(1))\binom n2\binom{n-2}d
 \frac{(d!)^2[d(d-1)]^d}{(dn)^{2d}}
 =(a_d+o(1))n^{2-d}.
\]
By~\eqref{eq:circuits} with $h=2$ this gives
$\Pp(\mathcal T)=\Pp\{\ell(A)=2\}=(a_d+o(1))n^{2-d}$.

There is no three-column circuit. With three nonzero coefficients,
a row cannot meet just one column, and meeting exactly two would
force the remaining coefficient to vanish. All three columns would
therefore coincide.

\smallskip
A relation on four distinct columns is unique up to scaling, since
two independent relations give one on fewer columns. A row meeting
the support $S$ in one or three positions would force the lone
coefficient on one side of that split to vanish. Some row must meet exactly two positions,
or all four columns would coincide. This gives a pair of opposite
coefficients, leaving a second opposite pair. If the magnitudes
differ, a row containing one member of a pair must contain its
partner, again giving equal columns. After relabeling and rescaling we have
\[
                       A_1+A_2=A_3+A_4.
\]

In the graph induced by $S$, each nonisolated vertex has degree two
and sees one vertex of each sign. In particular its same-sign partner
is also nonisolated. Any edge thus forces all four vertices to have
degree two, with edges $12,34$ and one of the two matchings across the
signs. Let $t$ be the degree still to be filled at each vertex, so that
$t=d$ for the empty graph and $t=d-2$ for a cycle.

\begin{figure}[!ht]
\centering
\begin{tikzpicture}[
  x=1cm,y=1cm,line width=.55pt, line join=round,
  support/.style={circle,draw,fill=white,inner sep=0pt,minimum size=14pt},
  ext/.style={circle,fill=black,inner sep=0pt,minimum size=4pt}]
\begin{scope}
  \foreach \s in {-1,1}{
    \foreach \b in {.54,1.34}{
      \draw (-1.31,.86*\s) -- (0,\b*\s) -- (1.31,.86*\s);
      \node[ext] at (0,\b*\s) {};
    }
    \draw (1.31*\s,.86) -- (2.02*\s,0) -- (1.31*\s,-.86);
    \node[ext] at (2.02*\s,0) {};
  }
  \node[support,label=left:$1$]  at (-1.31,.86) {$+$};
  \node[support,label=right:$3$] at ( 1.31,.86) {$-$};
  \node[support,label=left:$4$]  at (-1.31,-.86) {$-$};
  \node[support,label=right:$2$] at ( 1.31,-.86) {$+$};
  \node[font=\small] at (0,-1.95) {No edges in $S$ \quad $t=3,\ i=2$};
\end{scope}
\begin{scope}[xshift=7.05cm]
  \draw (-1.31,.86) rectangle (1.31,-.86);
  \foreach \s in {-1,1}{
    \draw (1.31*\s,.86) -- (2.02*\s,0) -- (1.31*\s,-.86);
    \node[ext] at (2.02*\s,0) {};
  }
  \node[support,label=left:$1$]  at (-1.31,.86) {$+$};
  \node[support,label=right:$2$] at ( 1.31,.86) {$+$};
  \node[support,label=left:$3$]  at (-1.31,-.86) {$-$};
  \node[support,label=right:$4$] at ( 1.31,-.86) {$-$};
  \node[font=\small] at (0,-1.95) {A $4$-cycle in $S$ \quad $t=1,\ i=1$};
\end{scope}
\end{tikzpicture}
\caption{Two cubic configurations with $A_1+A_2=A_3+A_4$.
Each signed vertex has $t$ exterior neighbors, shown as solid dots.
Exactly $i$ of these dots are adjacent to both $1$ and $3$.
Only edges incident to $S$ are shown.}\label{fig:four}
\end{figure}
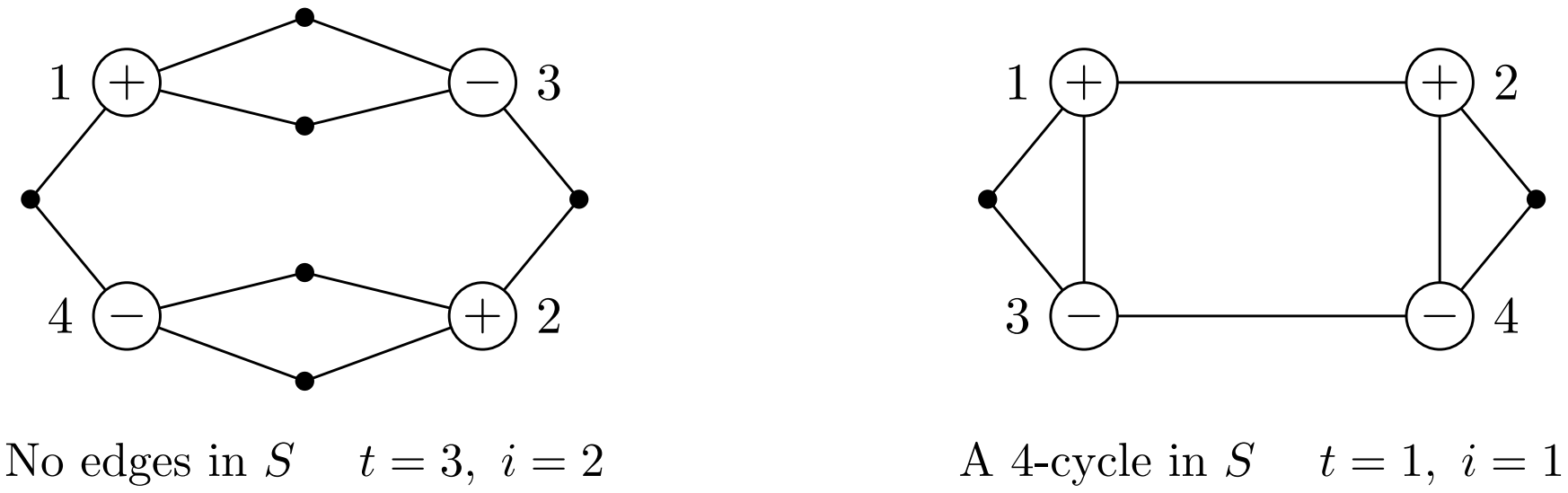

Let $e$ be the number of edges inside $S$ and $w$ the number of
exterior neighbors. A neighbor meeting all four vertices forces
$w\le 2t-1$. Since $e=2(d-t)$, the exposure in Lemma~\ref{lem:2.1}
then requires $4d-e-w\ge 2d+1$ hits. Such four-sets contribute
$O_d(n^{3-2d})$ in expectation. In all other cases each exterior neighbor
joins a positive vertex to a negative one. Let $i$ count the exterior
neighbors common to $1$ and $3$. With rows indexed by $1,2$ and
columns by $3,4$, the counts have the form
\[
                   \begin{pmatrix}i&t-i\\t-i&i\end{pmatrix}.
\]
For the empty graph we must discard both $i=0$ and $i=t$ to avoid
twins. For a cycle, label the negative vertices so that $13$ and $24$
are edges. Now only $14$ and $23$ can be twin pairs, and we discard
just $i=0$. Figure~\ref{fig:four} illustrates why $i=t$ is allowed in
this case.

\smallskip

There are three unordered sign partitions of $S$. Fix the order of
the vertices for each partition and each choice of internal edges.
Write $(x)_j=x(x-1)\cdots(x-j+1)$. For fixed $i$ the number of ways
to assign the exterior neighbors and the probability of each assignment
are, respectively,
\[
 \frac{(n-4)_{2t}}{(i!)^2((t-i)!)^2}
 \qquad\text{and}\qquad
 (1+o(1))\frac{(d!)^4[d(d-1)]^{2t}}{(dn)^{2d+2t}} .
\]
Here $e+4t=2d+2t$ edges are prescribed. They exhaust the ports
at each vertex of $S$.

Every retained set is a circuit. Conversely each four-column circuit
determines its sign partition uniquely, and we have counted it unless
some exterior vertex meets all four columns. By~\eqref{eq:circuits}
and Theorem~\ref{thm:1.1} with $L=4$,
\[
 \Pp(\det A=0,\mathcal T^c)
 =\E Y_4+O_d\big(n^{-\lceil5(d-2)/2\rceil}\big).
\]
Both this error and the omitted contribution $O_d(n^{3-2d})$ are
$o(n^{4-2d})$. Sum over the $3\binom n4$ choices of a four-set and
a sign partition, counting both cycles.
By $\sum_i\binom ti^2=\binom{2t}t$, the coefficient of $n^{4-2d}$ is
\[
 \frac{(d!)^4}{8d^{2d}}
 \left[
 \frac{(d-1)^{2d}}{(d!)^2}\left(\binom{2d}{d}-2\right)
 +\frac{2(d-1)^{2d-4}}{((d-2)!)^2}
       \left(\binom{2d-4}{d-2}-1\right)
 \right].
\]
This is $b_d$ in~\eqref{eq:1.3}. For $d=3$ the empty graph contributes
$64/9$ and the cycles contribute $16/9$. Adding $\Pp(\mathcal T)$
to~\eqref{eq:1.2} gives~\eqref{eq:1.1}.
\end{proof}

\section{Words over a fixed prime field}\label{sec:3}

Fix $D$ and $L$ as in Proposition~\ref{prop:2.2} and a prime
$p>d^{L/2}$. Write
\[
 k=d-1,\qquad J=\lceil(\log n)^2\rceil,\qquad q=p^J,\qquad Q=\log q.
\]
Suppose, along a subsequence, that
\begin{equation}\label{eq:3.1}
 \Pp\{L<\ell(A)<\infty\}\ge n^{-D}.
\end{equation}
Whenever $\ell(A)>L$, any $h\le L$ columns of $A$ admit a nonzero
integer minor of order $h$. Hadamard's inequality bounds its absolute
value by $d^{h/2}<p$. Thus even over $\Fp$ no nonzero vector in the
kernel has support of size at most $L$.

Erasing an edge can spoil the equations in $Az=0$ at its endpoints.
We therefore allow a small set of exceptional rows.
For a labeling $z$ of the vertices by $\Fp$, called a \emph{word},
its \emph{edge law} is the law of $(z_u,z_v)$ on a uniformly chosen
oriented edge $(u,v)$. We measure distance from uniformity in total
variation.

\begin{lemma}\label{lem:3.1}
Let $\delta$ be as in Lemma~\ref{lem:2.1}. Except on an event of
negligible probability, every $z\in\Fp^n$ with
$|\supp z|>\delta n$ and $|\supp(Az)|\le n^{1/5}$ has edge law
within $n^{-1/10}$ of uniform on $\Fp^2$.
\end{lemma}

\begin{proof}
We compare the entropy of the labels on a star with that on an edge,
as in Backhausz and Szegedy~\cite{BS18}.
M\'esz\'aros~\cite{Meszaros} gives a related
entropy estimate for the sum of independent matchings.

Following Huang~\cite{Huang}, prescribe
a root label at each vertex and
a proposed neighbor label at each of its ordered ports. Let $M_{ab}$
count the ports at roots labeled $a$ whose proposed neighbor label
is $b$. A pairing realizing this array must match ports of type $(a,b)$
to ports of type $(b,a)$. Hence $M$ is symmetric with even diagonal.
For such $M$, Stirling's formula gives the probability of realizing
a particular array as
\begin{equation}\label{eq:3.2}
 \frac{\prod_{a<b} M_{ab}!\prod_a(M_{aa}-1)!!}{(dn-1)!!}
 =\exp\big\{-\tfrac12dnH(P)+O_{d,p}(\log n)\big\},
 \qquad P=\frac M{dn}.
\end{equation}
Here we fix any ordering of $\Fp$ and take $(-1)!!=1$.

Fix $M$ and consider arrays with this table in which the neighbor
labels sum to zero at all but at most $n^{1/5}$ vertices.
If there are any such arrays, sample one uniformly. At a uniform
vertex write $Z$ for the root label and $Y_1,\ldots,Y_d$ for the
neighbor labels. The $d$ ports are exchangeable, so $(Z,Y_1)$ has
law $P$. Both marginals are the same measure $\mu$.

By subadditivity and concavity of entropy, the logarithm of the
number of arrays is at most $nH(Z,Y_1,\ldots,Y_d)$. With probability
at least $1-n^{-4/5}$ we have $Y_d=-\sum_{i<d}Y_i$. Recording the
exception indicator and, on an exception, the value of $Y_d$ costs
$O_p(n^{-4/5}\log n)$ in entropy per vertex. Put
\[
 \Delta=(d-1)H(Y_1\mid Z)-H(Y_1,\ldots,Y_{d-1}\mid Z)\ge0 .
\]
The pairing and the word determine the neighbor labels. Thus the
expected number of words with table $M$ and at most $n^{1/5}$
exceptional rows equals the array count times \eqref{eq:3.2}.
Its logarithm is at most
\begin{equation}\label{eq:3.3}
 -n\big[(d/2-1)I(Z;Y_1)+\Delta\big]+O_{d,p}(n^{1/5}\log n).
\end{equation}
Here we used $H(P)=H(Z)+H(Y_1\mid Z)$ and $H(Z)=H(Y_1)$. There are
at most $(dn+1)^{p^2}$ tables. Summing~\eqref{eq:3.3} in exponential
form over those
with $I(Z;Y_1)+\Delta>n^{-1/3}$ gives a negligible probability of
finding even one such word, also after conditioning on simplicity
by \eqref{eq:2.1}.

Fix a remaining table realized by a word with $|\supp z|>\delta n$.
The relative entropy of the law of
$(Z,Y_1,\ldots,Y_{d-1})$ with respect to $\mu^{\otimes d}$ is
$(d-1)I(Z;Y_1)+\Delta=O_d(n^{-1/3})$. For an additive character $\chi$
of $\Fp$, write $w=\sum_x\mu(x)\chi(x)$. Taking expectations in
$\overline{\chi(Y_d)}=\prod_{i<d}\chi(Y_i)$ off the exceptional rows
and applying Pinsker's inequality gives
\[
 \big|\overline w-w^{d-1}\big|=O_d(n^{-1/6}).
\]
Since $d\ge3$, either $|w|=O_d(n^{-1/6})$ or
$1-|w|=O_d(n^{-1/6})$. In the latter case, if $\chi$ is nontrivial,
$\mu$ assigns mass $1-O_{d,p}(n^{-1/6})$ to a single label. Indeed,
for independent $X,X'$ of law $\mu$ we have
$\E|\chi(X)-\chi(X')|^2=2(1-|w|^2)$, and distinct labels give
distinct $p$th roots of unity.

In this case only $o(n)$ rows see a label other than the common one. Some row
with zero sum thus sees $d$ copies of the common label, which must
be zero since $p>d$. This contradicts $|\supp z|>\delta n$.
All nontrivial character means are consequently $O_d(n^{-1/6})$.
Fourier inversion gives the corresponding $O_{d,p}(n^{-1/6})$ bound
on the distance of $\mu$ from uniform, and Pinsker's inequality
applied to $I(Z;Y_1)$ gives the same bound for $P$ on $\Fp^2$.
\end{proof}

\subsection{Prescribing the terminal values and sources}\label{sec:3.1}

Consider $N'=n-O(n^\beta)$ vertices, with $m=O(n^\beta)$ specified
vertices called \emph{terminals}, where $0<\beta<1/10$ will be chosen
below. Write $U$ for their set. The terminals have degree $d-1$ and
the other vertices have degree $d$. For even degree sum, let
$\mathcal G(N',m)$ be the uniform law on simple graphs with these
degrees in which $U$ is independent. In a uniform pairing the
probability of an edge within $U$ is $O_d(m^2/n)=o(1)$, so by
\eqref{eq:2.1} conditioning on both restrictions costs a bounded factor.

For a graph with adjacency matrix $B$, let
\[
 K(B)=\{z\in\Fp^{N'}:(Bz)_{U^c}=0\},
 \qquad x=z_U,\qquad f=(Bz)_U .
\]
We call $x$ the \emph{terminal values} and $f$ the \emph{terminal
sources}. A word is \emph{regular} if it is nonzero and its edge law
is within $2n^{-1/10}$ of uniform.

\begin{lemma}\label{lem:3.2}
For any prescribed $(x,f)\in\Fp^m\times\Fp^m$, the expected number
under $\mathcal G(N',m)$ of regular words in $K(B)$ with these
terminal values and sources is at most
\begin{equation}\label{eq:3.4}
 n^{C_{d,p}}p^{-m}.
\end{equation}
\end{lemma}

\begin{proof}
Fix the table $M$ in \eqref{eq:3.2}, now with $dN'-m$ ports and
$P=M/(dN'-m)$. Each terminal has a prescribed label and a prescribed
sum of its $d-1$ neighbor labels. There are at most $p^{(d-2)m}$
choices for all the terminal arrays.

Fix one such choice. For a uniform admissible completion let $P_0$
be the joint law of the root label $Z$ and first neighbor label $Y$
at a uniform interior vertex. Permuting the ports at any interior vertex preserves the prescribed
table, so all its ports have the same marginal law. The last label is
determined by the others, and the interior vertices contribute at most
\[
 (N'-m)\big[H(Z)+(d-1)H(Y\mid Z)\big]
\]
to the log count. For $m>0$ let $P_U$ be the law on the terminal ports. Then
\[
 P=(1-\theta)P_0+\theta P_U,\qquad
 \theta=\frac{(d-1)m}{dN'-m},\qquad \|P_0-P\|_1\le2\theta.
\]
For $m=0$ we have $P_0=P$. For a regular word, all entries of $R_t=P+t(P_0-P)$, $0\le t\le1$,
are $p^{-2}+O_{d,p}(n^{-1/10})$. Since $P_0-P$ has sum zero,
\[
 H(P_0)-H(P)
 =-\int_0^1\!\langle P_0-P,\log(p^2R_t)\rangle\,dt
 =O_{d,p}(mn^{-11/10}).
\]
The two marginals of $P$ agree. The same calculation on each marginal
gives $|H(Y)-H(Z)|=O_{d,p}(mn^{-11/10})$.
Since $H(Y\mid Z)\le H(Y)$,
\[
 \begin{aligned}
 H(Z)+(d-1)H(Y\mid Z)
 &=\tfrac d2 H(P_0)+(\tfrac d2-1)\big[H(Y\mid Z)-H(Z)\big]\\
 &\le \tfrac d2 H(P)+O_{d,p}(mn^{-11/10}).
 \end{aligned}
\]
Let $\pi$ be uniform on $\Fp^2$. The error summed over interior
vertices is $O_{d,p}(mn^{-1/10})=o(1)$. Combining the array count
with~\eqref{eq:3.2}, we find that the log expectation for this table
is bounded above, up to $O_{d,p}(\log n)$, by
\[
 \begin{aligned}
 &(d-2)m\log p+\tfrac12\big[d(N'-m)-(dN'-m)\big]H(P)\\
 &\qquad=-m\log p+\tfrac{d-1}2m\KL(P\|\pi)
 =-m\log p+o(1).
 \end{aligned}
\]
Here $\KL(P\|\pi)\le p^2\|P-\pi\|_2^2=O_p(n^{-1/5})$.
Summing over at most $(dn+1)^{p^2}$ tables and
conditioning on the graph restrictions gives \eqref{eq:3.4}.
\end{proof}

\subsection{The trees at the marked edges}\label{sec:3.2}

Choose a positive integer $\ell_0$ with $k^{\ell_0}>\max\{L,10d\}$.
Set $C_{\mathrm{tree}}=1000d$ and take $0<\beta<1/10$ so small that
$2C_{\mathrm{tree}}\beta\log d<1/25$. Put
\begin{equation}\label{eq:3.5}
 \alpha=\beta/4,\quad s=\lfloor n^\alpha\rfloor,\quad
 r=2s,\quad N=\lfloor n^\beta\rfloor,\quad
 R=\lceil C_{\mathrm{tree}}\beta\log n\rceil .
\end{equation}
Sample $s$ edges uniformly without replacement and orient each by
an independent fair coin. The \emph{tree condition} requires their
neighborhoods of radius $R+2\ell_0+5$ to be disjoint trees. Since we
will mark graphs in the rare event of~\eqref{eq:3.1}, we need an
$o(1)$ failure bound over the marks for each graph outside a set of
negligible probability.

Call a vertex bad if its ball of radius $h=R+2\ell_0+8$ contains a
cycle. For large $n$, $d^{2h+4}\le n^{1/20}$. In the pairing model,
the probability that $b$ specified distinct vertices are all bad and
have disjoint balls of radius $h+1$ is at most
\[
 \left(C_{d,b}d^{2h+4}/n\right)^b
\]
for every fixed $b$. Explore the balls in turn, pairing all ports at
distance at most $h$ from the current root, including those in the last
layer. Stop on meeting a previous ball or a later root. Each exploration
must have an internal collision. Given the preceding explorations,
its probability is $O_{d,b}(d^{2h+4}/n)$ by a union bound over the
$O_d(d^{h+1})$ ports exposed and the possible collision partners.

If more than $n^{1/3}$ vertices are bad, we can greedily choose at
least $c(d)n^{1/3}/d^{2h+4}$ of them with disjoint enlarged balls.
Comparing the number of ordered $b$-tuples thus obtained with its
expectation gives a probability bound of
$O_{d,b}((d^{4h+8}/n^{1/3})^b)=O_{d,b}(n^{-7b/30})$.
We may take $b$ arbitrarily large and then condition on simplicity.
On every graph with at most $n^{1/3}$ bad vertices, the probability
over the marks of hitting a bad vertex or of two marked neighborhoods
meeting is
\[
 O_d\big(sn^{-2/3}+s^2d^{2h+4}/n\big)=o(1).
\]

Erase the marked edges. Under the tree condition their $r$ endpoints
root disjoint $k$-ary trees to depth $R+2\ell_0+5$. A step deletes
a current terminal and makes its $k$ children terminals. Consider any history
of at most $N$ steps within depth $R$, allowing relabeling between
steps. After $j$ steps write $B_j$ for the adjacency matrix and $U_j$
for the terminals. They form an independent set of size
$m_j=r+(k-1)j$.

\begin{lemma}\label{lem:3.3}
Suppose $\ell(A)>L$, the event in \eqref{eq:2.2} does not occur,
and the conclusion of Lemma~\ref{lem:3.1} and the tree condition
both hold. At every stage of every such history, all nonzero words
in $K(B_j)$ are regular.
\end{lemma}

\begin{proof}
Undo the relabelings and extend a nonzero $z\in K(B_j)$ by zero at the deleted vertices
and put $S=\supp z$. In the original graph $Az$ can be nonzero only
on deleted vertices and current terminals, which together include both
ends of each erased edge. Any vertex of $S$ adjacent to a deleted
vertex or a current terminal lies at a current terminal or one level
below it. Deletions proceed outward from each root, and an erased edge can
only join two original roots.

If $|S|\le L$, the minor bound at the start of this section gives
$Az\ne0$ over $\Fp$. Thus at least one vertex of $S$ lies on the two
levels just described. If $L<|S|\le\delta n$, each row in $N_1(S)$
has nonzero sum. There are at least $|S|/10$ such rows, so at least
$|S|/(10d)$ vertices of $S$ lie on these levels.

Take any of these vertices. At each of its $k$ children the sum is zero,
and the parent's contribution is nonzero. Hence each child has a child
of its own in $S$. After $\ell_0$ repetitions this gives at least
$k^{\ell_0}$ descendants in $S$ per starting vertex, still at depth
at most $R+1+2\ell_0$. The subtrees
rooted at the current terminals are disjoint. Within one subtree,
starts on the same level have disjoint branches, and starts on different
levels yield descendants at different depths. In either size range
the count exceeds $|S|$ by the choice of $\ell_0$.

We have proved $|S|>\delta n$. Since $|\supp(Az)|\le j+m_j\le n^{1/5}$
for large $n$, Lemma~\ref{lem:3.1} applies to the extension. Erasing
edges and deleting vertices removes only $O_d(r+N)$ edges, changing
the edge law by $O_d((r+N)/n)=o(n^{-1/10})$.
\end{proof}

\section{The boundary relation of an erased matching}\label{sec:4}

For the moment condition only on the marked edges forming an induced
matching, an event of probability $1-O_d(s^2/n)$. Order the left and right
endpoints independently and uniformly, relabel them by two fixed lists
$L_1,\ldots,L_s$ and $R_1,\ldots,R_s$, and relabel the remaining vertices
uniformly. In this \emph{reference experiment}, $B_0$ has law
$\mathcal G(n,r)$ and the missing edges give an independent uniform
permutation $P$ from the left list to the right. Indeed, every residual
graph and every matching between the lists have the same number of
preimages under the marking and relabeling. We shall use this independence
before imposing any conditions on the null vectors or the tree
neighborhoods.

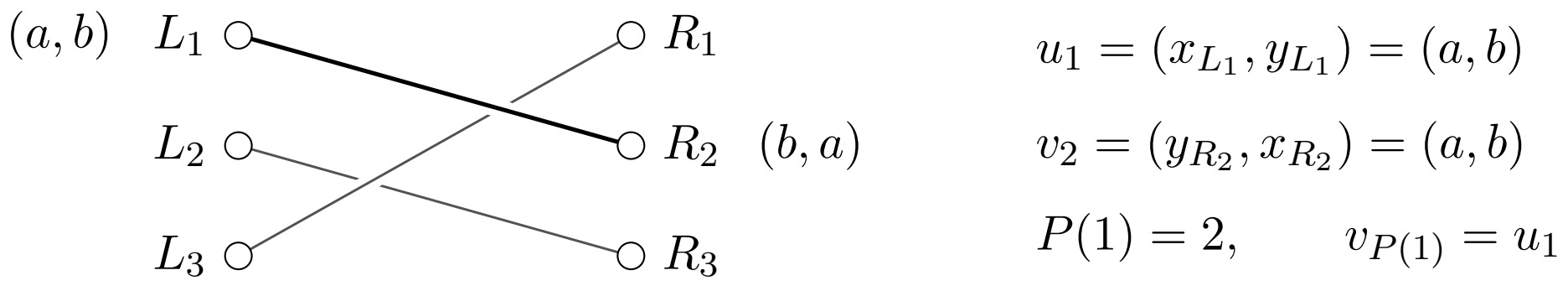
\begin{figure}[!ht]
\centering
\begin{tikzpicture}[x=1cm,y=1cm,
  port/.style={circle,draw,fill=white,inner sep=0pt,minimum size=6pt},
  match/.style={line width=.55pt,draw=black!68}]
  \draw[match] (0,0)--(3.1,-.87);
  \draw[match,preaction={draw=white,line width=3.8pt}] (0,-.87)--(3.1,.87);
  \draw[line width=.95pt,preaction={draw=white,line width=4pt}] (0,.87)--(3.1,0);
  \foreach \i/\y in {1/.87,2/0,3/-.87}{
    \node[port,label=left:$L_{\i}$] at (0,\y) {};
    \node[port,label=right:$R_{\i}$] at (3.1,\y) {};
  }
  \node[anchor=east] at (-.86,.87) {$(a,b)$};
  \node[anchor=west] at (3.96,0) {$(b,a)$};
  \node[anchor=west] at (6.16,.75) {$u_1=(x_{L_1},y_{L_1})=(a,b)$};
  \node[anchor=west] at (6.16,0) {$v_2=(y_{R_2},x_{R_2})=(a,b)$};
  \node[anchor=west] at (6.16,-.75) {$P(1)=2,\qquad v_{P(1)}=u_1$};
\end{tikzpicture}
\caption{The erased matching. The labels at the ends of the bold edge
give $(x,y)$ in that order, with $y=-f$. Reversing the coordinates
on the right gives $v_{P(i)}=u_i$ on each matched edge.}\label{fig:matching}
\end{figure}

Write $x=z_{U_0}$, $f=(B_0z)_{U_0}$ and $y=-f$. If $P(i)=h$,
restoring $L_iR_h$ requires $y_{L_i}=x_{R_h}$ and $y_{R_h}=x_{L_i}$.
We reverse the coordinates on the right (Figure~\ref{fig:matching}) and set
\[
 u_i=(x_{L_i},y_{L_i}),\qquad v_h=(y_{R_h},x_{R_h})\qquad(1\le i,h\le s).
\]
The endpoint equations are $v_{P(i)}=u_i$ for all $i$, or $v=Pu$
with the convention $(Pu)_{P(i)}=u_i$.

In this section $j$ denotes the precision modulo $p^j$, with $1\le j\le J$.
Over $\mathcal A_j=\mathbb Z/p^j\mathbb Z$ let $\mathcal L_j$ consist
of the pairs $(u,v)$ obtained from all solutions of $(B_0z)_{U_0^c}=0$.
Put $C=\mathcal L_1$. The graph $\mathcal M_{P,j}$ of $v=Pu$ and the
boundary relation $\mathcal L_j$ are both isotropic for the alternating form
\begin{equation}\label{eq:4.1}
 \Omega((u,v),(u',v'))=\sum_{i=1}^s
    \big(\omega(u_i,u'_i)-\omega(v_i,v'_i)\big),
 \qquad \omega(a,b)=a_1b_2-a_2b_1.
\end{equation}
On $\mathcal M_{P,j}$ the two sums agree by permutation. On
$\mathcal L_j$ their difference is
$(B_0z)^{\top}z'-z^{\top}B_0z'=0$.

\subsection{The code and a typical null vector}
Let $\mathcal H=\Fp^2$, $M=|\mathcal H|=p^2$ and
$t=\lfloor s^{7/10}\rfloor$. The weight of a word in $\mathcal H^{2s}$
is the number of its nonzero $\mathcal H$-symbols. Call $C$ \emph{good}
if the following hold.
\begin{enumerate}
\item The map $K(B_0)\to C$ is injective and every nonzero word of $C$
has weight at least $r/5$.
\item The two projections of $C$ into $\mathcal H^s$ have images of
codimension at most $s^{1/10}$ over $\Fp$.
\item Whenever $(u,v)\in C\setminus\{0\}$ and $u$ is supported on the first
$t$ positions, the empirical distribution of $v$ is within $s^{-1/20}$ of
uniform on $\mathcal H$. The same holds with $u$ and $v$ interchanged.
\end{enumerate}

\begin{lemma}\label{lem:4.1}
In the reference experiment the probability that all nonzero words of
$K(B_0)$ are regular but the code is not good is negligible.
For a good code, $\dim C=r$ and the ordinary dot-product dual has
minimum weight at least $r/5$. Each $\mathcal L_j$ is a free isotropic
direct summand of rank $r$, and reduction maps $\mathcal L_{j+1}$
onto $\mathcal L_j$ for $j<J$.
\end{lemma}

\begin{proof}
There are at most $2^r p^{2r/5}$ terminal arrays of weight at most $r/5$,
including the zero array. By Lemma~\ref{lem:3.2}, the expected number of
regular words giving any of them is at most
$n^{C_{d,p}}2^r p^{-3r/5}$, which is negligible. Thus, on the event that
every nonzero word is regular, up to a negligible exception the boundary
map is injective and $C$ has the required minimum weight.

Injectivity gives $\dim C\ge r$ since there are only $n-r$ equations off
the terminals. Isotropy gives the reverse inequality. In particular
$C=C^{\perp_\Omega}$, so the ordinary dual is obtained from $C$ by signed
coordinate interchanges within pairs, preserving weight. The $n-r$ rows
off the terminals are independent modulo $p$. A full-size minor of these
rows is therefore a unit at every precision. Solving on this minor gives
a free module of rank $r$ with compatible bases under reduction. In these
bases the boundary map also has a unit minor by injectivity modulo $p$,
which proves the assertions about the $\mathcal L_j$.

There are $p^r$ arrays with $u=0$, so their expected number of nonzero
regular preimages is at most $n^{C_{d,p}}$. Once the first condition holds, $\dim C=\dim\mathcal H^s$, so
the codimension of the first projection equals the dimension of its
kernel. If this exceeds $s^{1/10}$ and every nonzero word is regular, the
count is at least $p^{s^{1/10}}-1$. Markov's inequality applies to either
projection.

For the last condition there are at most $p^{2t}$ choices of $u$.
Among the $p^r$ possible $v$, a fraction at most
$\exp(-c_p s^{9/10})$ violate the empirical bound, by a binomial tail
estimate for each of the $M$ symbols. Summing \eqref{eq:3.4} over these
pairs costs at most $n^{C_{d,p}}p^{2t}\exp(-c_p s^{9/10})$.
The estimate is unchanged on exchanging the two sides.
\end{proof}

For the word supplied by an integral null vector we use a tighter
tolerance. Call $u\in\mathcal H^s$ \emph{typical} if
\begin{equation}\label{eq:4.2}
 \left|\#\{i:u_i=b\}-s/M\right|\le 3\sqrt{s\log n}
 \qquad(b\in\mathcal H).
\end{equation}
On each singular graph fix a primitive integral null vector by rational
elimination before marking any edges. Carry this vector along under
relabeling. Under the graph hypotheses of Lemma~\ref{lem:3.3} its reduction
modulo $p$ is nonzero, and the minor bound and the singleton row condition
exclude supports of size at most $\delta n$. Its oriented-edge law is
therefore within $n^{-1/10}$ of uniform by Lemma~\ref{lem:3.1}.

For each $b$, count the oriented marks with ordered pair of reduced labels
$b$. Before conditioning on an induced matching, this count has mean
within $sn^{-1/10}$ of $s/M$ and variance $O(s)$, by sampling without
replacement and orienting independently. Since
$sn^{-1/10}=o(\sqrt{s\log n})$, Chebyshev's inequality bounds the
probability of a deviation from $s/M$ larger than $3\sqrt{s\log n}$
for any of the $p^2$ symbols by $O_p(1/\log n)$. On the tree event
the counts are exactly the multiplicities in~\eqref{eq:4.2}. Thus on
each such graph with at most $n^{1/3}$ bad vertices,
Section~\ref{sec:3.2} gives both the tree condition and~\eqref{eq:4.2}
for a proportion $1-o(1)$ of markings, uniformly in the graph.

\subsection{Cancellation of quadratic phases}
Fix a good code. For $c=(u,v)\in C$ put
\[
 \mu(c)=\Pp_P\{c\in\mathcal M_{P,1}\}\,\mathbf 1_{\{u\text{ typical}\}},
 \qquad e_p(x)=\exp(2\pi i x/p).
\]
Write $\mu(C)=\sum_{c\in C}\mu(c)$. A matched word has the same
histogram on both sides. In particular
$\sum_i g(u_i)-\sum_i g(v_i)$ vanishes on the support of $\mu$ for
every quadratic form $g$, regardless of the rank of this difference on
$C$. To account for the phases introduced by fixing the two histograms,
we measure rank modulo the space
\[
 \mathcal U=\left\{c\longmapsto \sum_i g(u_i)+\sum_i h(v_i)
   : g,h\text{ homogeneous quadratic forms on }\mathcal H\right\}.
\]
For a quadratic form $W$ on $C$, write
$\rho_*(W)=\min_{W'\in\mathcal U}\operatorname{rank}(W+W')$,
where rank refers to the symmetric matrix of the form.

\begin{lemma}\label{lem:4.2}
There is a constant $B_*>0$ such that $\mu(C)\le n^{B_*}$.
For every fixed $A_*>0$ there is $C_{\mathrm{rk}}>0$ such that, uniformly over good codes,
\begin{equation}\label{eq:4.3}
 \rho_*(W)\ge C_{\mathrm{rk}}\log n
 \quad\Longrightarrow\quad
 \left|\sum_{c\in C}\mu(c)e_p(W(c))\right|\le n^{-A_*}.
\end{equation}
\end{lemma}

\begin{proof}
For a common histogram $(m_z)_{z\in\mathcal H}$ the matching probability
is $\prod_z m_z!/s!$. Put $\nu_z=m_z/s$. For a typical histogram,
Stirling's formula gives
\[
 \log\left(M^s\frac{\prod_z m_z!}{s!}\right)
 =s\sum_z \nu_z\log(M\nu_z)+O_p(\log s)=O_p(\log n).
\]
In the Taylor expansion of $\sum_z\nu_z\log(M\nu_z)$ the linear
term vanishes since $\sum_z(\nu_z-1/M)=0$. The remainder is
$O_p(\sum_z(\nu_z-1/M)^2)=O_p((\log n)/s)$ by~\eqref{eq:4.2}.
Each word thus has mass at most $M^{-s}n^{O_p(1)}$, and $|C|=M^s$.

There are at most $(s+1)^M$ histograms. To extract the indicator of one
of them for $u$, integrate $\prod_i a(u_i)\prod_z a(z)^{-m_z}$ over
independent uniform unit phases $a(z)$. Using a second family for $v$,
we reduce the left-hand sum in \eqref{eq:4.3}, up to a factor $n^{O_p(1)}$,
to bounding
\begin{equation}\label{eq:4.4}
 \left|\E_{c\in C}e_p(W(c))\prod_{i=1}^s a(u_i)b(v_i)\right|,
 \qquad |a(x)|=|b(x)|=1\quad(x\in\mathcal H).
\end{equation}
The expectation is uniform, as are the averages defining Fourier
coefficients. Fix a small $\epsilon>0$ depending only on $p$. We consider
the distances of $a$ and $b$ in normalized $L^2(\mathcal H)$ to phases
$\lambda e_p(g)$ with $|\lambda|=1$ and $g$ a polynomial of degree at most two.

\smallskip
\noindent\textit{One phase is far from quadratics.}
Suppose that $b$ has distance at least $\epsilon$. There is a shift
$h\in\mathcal H$ such that every Fourier coefficient of
$b(x+h)\overline{b(x)}$ has modulus at most $1-\eta$ for some
$\eta=\eta(p,\epsilon)>0$. To see this, compactness reduces the claim
to the equality case. If each derivative has a Fourier coefficient of
modulus one, it is a constant times a character $e_p(\lambda(h)\cdot x)$.
Taking two successive shifts shows that $\lambda$ is additive, hence
linear. Commuting the shifts gives
$\lambda(h)\cdot h'=\lambda(h')\cdot h$. Dividing $b(x)$ by
$e_p(\lambda(x)\cdot x/2)$ leaves a function with constant derivatives,
hence a constant times a character.

Let $F$ be the integrand in \eqref{eq:4.4} and let $T\subset C$ be the
subspace where $u$ is supported on the first $t$ positions. Its dimension
is at least $r-2(s-t)=2t$. Averaging over $T$ and applying Cauchy--Schwarz,
we get
\[
 |\E_{c\in C} F(c)|^2\le
 \E_{\tau\in T}\left|\E_{c\in C}F(c+\tau)\overline{F(c)}\right|.
\]
For $\tau\ne0$, at least $s/(2M)$ entries on the $v$ side of $\tau$ are
equal to $h$ by the third condition on the code. The derivative of $e_p(W)$
is a character times a constant. Expand the at most $t$ nonconstant
derivatives on the $u$ side in Fourier series. Each has Fourier
$\ell^1$ norm at most $\sqrt M=p$ by Parseval. Averaging each resulting
character of $C$ over the kernel of the $v$ projection either kills it
or gives a character $e_p(\xi\cdot v)$ on $V=\pi_v(C)$.
Write $\tau_v$ for the second projection of $\tau$ and
$D_hb(x)=b(x+h)\overline{b(x)}$. By character orthogonality,
\[
 \E_{v\in V}e_p(\xi\cdot v)\prod_i D_{\tau_{v,i}}b(v_i)
 =\sum_{\zeta\in V^\perp}\prod_i
       \widehat{D_{\tau_{v,i}}b}(-\xi_i-\zeta_i),
\]
where $\widehat f(\xi)=\E_x f(x)e_p(-\xi\cdot x)$.
The sum has at most $p^{s^{1/10}}$ terms, each of modulus at most
$(1-\eta)^{s/(2M)}$.
Including $\tau=0$ yields
\[
 |\E_{c\in C} F(c)|^2
 \le p^{-2t}+p^{t+s^{1/10}}(1-\eta)^{s/(2M)}.
\]
This is negligible. If $a$ is far from quadratics, interchange the sides.

\smallskip
\noindent\textit{Both phases are close to quadratics.}
Divide out the approximating phases and absorb their polynomials into
$W$. The resulting polynomial on $C$ has quadratic rank
$h_0\ge\rho_*(W)$. Its phase has Fourier transform supported on an affine
space of dimension $h_0$ and of modulus $p^{-h_0/2}$ there. In coordinates
diagonalizing the quadratic part, the radical imposes linear character
constraints and the other coordinates give one-variable Gauss sums.

Each residual phase is within $\epsilon$ of $1$ in $L^2$. Its constant
Fourier coefficient has modulus at most one and the others at most
$\epsilon$. In the product over all $r$ paired positions, an ambient frequency
of weight $j$ thus has coefficient of modulus at most $\epsilon^j$. The sum of these
bounds for $j\ge r/20$ is at most $2^r(M\epsilon)^{r/20}$ when
$M\epsilon<1$.

Let $\pi$ restrict ambient frequencies to $C$, and let $\Sigma$
be the negative of the affine Fourier support above. For a uniform set
$I$ of $\lfloor r/6\rfloor$ paired positions, put
\[
 A_I=\{\xi:\supp\xi\subseteq I,\ \pi\xi\in\Sigma\}.
\]
For $j=\operatorname{wt}\xi<r/20$ and large $r$,
$\Pp(\supp\xi\subseteq I)=(\lfloor r/6\rfloor)_j/(r)_j\ge10^{-j}$.
On frequencies supported in $I$ the restriction map is injective by the
dual distance. Thus $A_I$ is empty or affine of dimension at most $h_0$.
Choose at most $h_0$ paired positions containing scalar pivot coordinates
for $A_I$. Projection onto these positions is injective and cannot
increase weight. For $10\epsilon<1$ this gives
\[
 \sum_{\substack{\pi\xi\in\Sigma\\\operatorname{wt}\xi<r/20}}
     \epsilon^{\operatorname{wt}\xi}
 \le \E_I\sum_{\xi\in A_I}(10\epsilon)^{\operatorname{wt}\xi}
 \le \big(1+10(M-1)\epsilon\big)^{h_0}.
\]
Choose $\epsilon$ so that $10\epsilon<1$,
$1+10M\epsilon\le p^{1/6}$ and $2(M\epsilon)^{1/20}<1$.
We obtain the bound
\[
 p^{-h_0/2}(1+10M\epsilon)^{h_0}+2^r(M\epsilon)^{r/20}
 \le p^{-h_0/3}+\exp(-c_p r)
\]
in~\eqref{eq:4.4}. If extracting the histograms costs at most $n^{C(p)}$,
then $C_{\mathrm{rk}}>3(A_*+C(p)+1)/\log p$ suffices for~\eqref{eq:4.3}.
\end{proof}

\subsection{One more digit}
Suppose for a moment that the boundary relation is the graph of a map
$y=Tx$ in the original terminal coordinates. Isotropy then says that
$T$ is symmetric. Two lifts of the same graph from $p^j$ to $p^{j+1}$
differ by $p^j$ times a symmetric matrix over $\Fp$, which is determined
by its quadratic form. We need this description even when $x$ fails to
determine $y$.

Fix a prefix $\mathcal L_j$ arising from a good code, $1\le j<J$.
A lift is a free isotropic direct summand of rank $r$ over
$\mathcal A_{j+1}$ reducing onto $\mathcal L_j$. Choose a reference
lift $\mathcal L_*$ by a fixed rule depending only on the prefix.
For any lift $\mathcal L$ and
$c\in C$, take $w\in\mathcal L_j$ reducing to $c$ and lift $w$ to
$w_{\mathcal L}\in\mathcal L$ and $w_*\in\mathcal L_*$. Put
\begin{equation}\label{eq:4.5}
 W_{\mathcal L}(c)=\Omega\left(\frac{w_{\mathcal L}-w_*}{p^j},c\right)
 \quad\text{in }\Fp,
\end{equation}
where division identifies the ideal $(p^j)$ in $\mathcal A_{j+1}$ with
$\Fp$.

This is a well-defined quadratic form, and it determines $\mathcal L$.
Lift a common basis of $\mathcal L_j$ in the two modules.
Subtracting the basis lifts and dividing by $p^j$ gives a linear map
$T_{\mathcal L}\colon C\to\mathcal H^{2s}/C$. Only the coefficients of $w$ modulo
$p$ enter the difference. Since $\mathcal L$ is a direct summand,
the kernel of reduction on it is $p^j\mathcal L$, and likewise for
$\mathcal L_*$. After division, changing either lift adds an
element of $C$. Conversely, $T_{\mathcal L}$ determines the lifted module, since
adding $p^j$ times a vector reducing into $C$ leaves a basis lift in
the same module. For symmetry, write the lifted basis matrices as
$E_*$ and $E_*+p^jD$ and let $S$ represent $\Omega$. Subtracting the
two isotropy identities gives
\[
 0\equiv p^j(D^\top S E_*+E_*^\top S D)\pmod{p^{j+1}},
\]
since $2j\ge j+1$. Thus $D^\top S E_*$ is symmetric modulo $p$,
or equivalently $\Omega(T_{\mathcal L}c,c')=\Omega(T_{\mathcal L}c',c)$.
The pairing of $\mathcal H^{2s}/C$ with $C$ is perfect because
$C=C^{\perp_\Omega}$. Polarization of \eqref{eq:4.5} in odd
characteristic recovers the symmetric bilinear form and hence $T_{\mathcal L}$.

Now suppose $c$ has a representative $w$ in
$\mathcal L_j\cap\mathcal M_{P,j}$. Choose one such $w$ before specifying
$\mathcal L$, and lift it to $w_*$ as above and to
$w_{\mathcal M}\in\mathcal M_{P,j+1}$. If \emph{any}
$z\in\mathcal L\cap\mathcal M_{P,j+1}$ reduces to $c$ modulo $p$, both
$\Omega(w_{\mathcal L},z)$ and $\Omega(w_{\mathcal M},z)$ vanish modulo
$p^{j+1}$. Their difference is divisible by $p^j$ already in its first
argument. Dividing gives the necessary condition
\begin{equation}\label{eq:4.6}
 W_{\mathcal L}(c)+b(c,P)=0,\qquad
 b(c,P)=\Omega\left(\frac{w_*-w_{\mathcal M}}{p^j},c\right)
 \quad\text{in }\Fp.
\end{equation}
The prefix and the matching determine the offset $b(c,P)$ before we
choose the next lift. In particular, $z$ need not reduce to our chosen $w$
modulo $p^j$. A single test therefore covers all intermediate
representatives of $c$.

\subsection{Lists of lifts}
\begin{proposition}\label{prop:4.3}
There is a deterministic family of at most $\exp(O_{d,p,D}(r^2\log n))$
possibilities for $\mathcal L_J$ with the following property.
Except on an event of probability $o(n^{-D})$ in the reference experiment,
if the code is good and some point of
$\mathcal L_J\cap\mathcal M_{P,J}$ reduces modulo $p$ to a word with
typical $u$, then $\mathcal L_J$ belongs to the family.
\end{proposition}

\begin{proof}
Condition on the code being good, assuming this event has positive
probability. It depends only on the residual graph, so $P$ remains
independent and uniform. For a given prefix $\mathcal L_j$ and $c=(u,v)\in C$,
let $I_j(c,P)$ indicate that $u$ is typical and $c$ has a representative
in $\mathcal L_j\cap\mathcal M_{P,j}$. Put
$M_j=M_j(\mathcal L_j)=\E_P\sum_{c\in C}I_j(c,P)$. Reduction gives
\[
 0\le M_{j+1}\le M_j\le M_1=\mu(C)\le n^{B_*}.
\]
At each prefix of positive probability let $\nu$ denote the conditional
law of the next form $W_{\mathcal L}$, without observing $P$. Set
$A_*=2B_*+2D+12$ and take $C_{\mathrm{rk}}$ from Lemma~\ref{lem:4.2} for this
$A_*$. Put $h=\lceil C_{\mathrm{rk}}\log n\rceil$.
Use the pseudometric $\rho_*(W-W')$ on forms. Its triangle inequality
follows from subadditivity of rank and linearity of $\mathcal U$.
Take a maximal disjoint collection of radius-$h$ balls of $\nu$-mass
greater than $n^{-A_*}$, breaking ties by a fixed rule. There are at most
$n^{A_*}$ such balls. Double their radii and list all lifts in the union.
Each unlisted form has a radius-$h$ ball of mass at most $n^{-A_*}$,
by maximality. Let $\nu_{\mathrm{off}}$ be the restriction of $\nu$ to the
unlisted forms and $b_0$ its total mass.

For every $\lambda\in\Fp^\times$, Cauchy--Schwarz gives
\[
\begin{aligned}
 &\sum_{c\in C}\mu(c)
      \left|\int e_p(\lambda W(c))\,d\nu_{\mathrm{off}}(W)\right|\\
 &\quad\le \mu(C)^{1/2}
 \left(\iint\left|\sum_{c\in C}\mu(c)e_p\big(\lambda(W-W')(c)\big)\right|
       \,d\nu_{\mathrm{off}}(W)\,d\nu_{\mathrm{off}}(W')\right)^{1/2}\\
 &\quad\le n^{B_*/2}\big(n^{B_*-A_*}+n^{-A_*}\big)^{1/2}
 \le n^{-D-5}.
\end{aligned}
\]
The close pairs have $\nu_{\mathrm{off}}\otimes\nu_{\mathrm{off}}$-mass at most
$n^{-A_*}$, and \eqref{eq:4.3} applies to the rest since scaling by
$\lambda$ preserves $\rho_*$.

Set the offset $b(c,P)$ to zero on $\{I_j(c,P)=0\}$ and put
$\psi_\lambda(c)=\int e_p(\lambda W(c))\,d\nu_{\mathrm{off}}(W)$.
Given the prefix and goodness, $P$ is independent of the next lift.
Expanding the necessary condition~\eqref{eq:4.6}, we obtain
\[
 \begin{aligned}
 &\E[\mathbf1_{\{\text{unlisted}\}}M_{j+1}\mid\mathcal L_j]\\
 &\quad\le \frac{b_0}{p}M_j+
 \frac1p\sum_{\lambda\ne0}\sum_{c\in C}
 \psi_\lambda(c)\E_P[I_j(c,P)e_p(\lambda b(c,P))].
 \end{aligned}
\]
The second term is real and has absolute value at most
$p^{-1}\sum_{\lambda\ne0}\sum_c\mu(c)|\psi_\lambda(c)|$,
since $\E_P I_j(c,P)\le\mu(c)$. The preceding estimate now gives
\begin{equation}\label{eq:4.7}
 \E\big[\mathbf 1_{\{\text{unlisted}\}} M_{j+1}\mid\mathcal L_j\big]
 \le \frac{b_0}{p} M_j+n^{-D-5}.
\end{equation}
The listed lifts contribute at most $(1-b_0)M_j$ by monotonicity.
Conditioning further on an unlisted lift, when $b_0>0$, would divide
the error in~\eqref{eq:4.7} by $b_0$. We keep the indicator instead.

Let $U'_j$ count unlisted transitions up to $\mathcal L_j$, capped at
$u_*=\lceil(D+B_*+3)\log_p n\rceil$. This is a function of $\mathcal L_j$
since reduction recovers all earlier prefixes. On $U'_j<u_*$,
\[
 \begin{aligned}
 \E\big[p^{U'_{j+1}}M_{j+1}\mid\mathcal L_j\big]
 &\le p^{U'_j}\left[(1-b_0)M_j+
             p\left(\frac{b_0}p M_j+n^{-D-5}\right)\right]\\
 &\le p^{U'_j}M_j+p^{u_*}n^{-D-5}.
 \end{aligned}
\]
At the cap the same bound follows from $M_{j+1}\le M_j$.
Iteration gives
\[
 \E\big[\mathbf 1_{\{U'_J=u_*\}}M_J\big]
 \le p^{-u_*}n^{B_*}+Jn^{-D-5}=o(n^{-D}).
\]
This bounds the probability of reaching the cap and finding a compatible
point with typical $u$, since such a matching contributes at least one
word to the count defining $M_J$.

Use all paths staying below the cap for the deterministic family.
The initial space has at most $p^{2r^2}$ choices, by counting bases.
Each listed step has at most $n^{A_*}p^{6+4hr}$ choices, since
$\dim\mathcal U\le6$ and a matrix of rank at most $2h$ factors through
$\Fp^{2h}$. An arbitrary step has at most $p^{r(r+1)/2}$ choices by
\eqref{eq:4.5}. Including the choice of unlisted steps, the logarithm of
the number of paths is at most
\[
 O_{d,p,D}\big(r^2+J+Jr\log n+u_*r^2\big)
 =O_{d,p,D}(r^2\log n).
\]
\end{proof}

\section{Deleting terminals and observing a random block}\label{sec:5}

We return to the deletion process of Section~\ref{sec:3.2}, with $j$
counting deletions. Each step replaces a terminal by its $k$ neighbors.
The children receive the same source, and their values sum to the
parent's source. We observe only a small block, recording its entries
in sample order without the vertex names.

\subsection{The law of the deletion history}

In the original experiment restrict to graphs satisfying
$L<\ell(A)<\infty$ on which the event in~\eqref{eq:2.2} does not
occur, the conclusion of Lemma~\ref{lem:3.1} holds and at most $n^{1/3}$
vertices are bad in the sense of Section~\ref{sec:3.2}. These
restrictions discard probability $o(n^{-D})$ by the choice of $L$.
Let $\mathcal E_0$ also require the tree condition and~\eqref{eq:4.2}
for the previously selected null vector. The two conditions on the
marks hold with probability $1-o(1)$ uniformly on the retained graphs.
By~\eqref{eq:3.1},
\[
 \Pp(\mathcal E_0)\ge(1-o(1))
 \big(\Pp\{L<\ell(A)<\infty\}-o(n^{-D})\big)
 \ge (1-o(1))n^{-D}.
\]
The tree condition implies that the marks form an induced matching.
Conditioning on the latter event and carrying the selected vector
through the relabeling gives
$\Pp_{\mathrm{ref}}(\mathcal E_0)\ge\Pp(\mathcal E_0)$.

Let $\mathcal E$ be the part of $\mathcal E_0$ on which $C$ is good
and $\mathcal L_J$ belongs to the family of Proposition~\ref{prop:4.3}.
On $\mathcal E_0$ every nonzero word in $K(B_0)$ is regular by
Lemma~\ref{lem:3.3}, and the selected vector gives a compatible point
modulo $q$ with typical $u$. Hence Lemma~\ref{lem:4.1} and
Proposition~\ref{prop:4.3} give
\[
 \Pp_{\mathrm{ref}}(\mathcal E_0\setminus\mathcal E)=o(n^{-D}),
 \qquad \Pp_{\mathrm{ref}}(\mathcal E)\ge n^{-D}/2
\]
for all sufficiently large $n$.

Starting with $B_0$, choose a terminal uniformly at each step, using
fresh randomness. Delete this parent and declare its $k$ neighbors to
be terminals. Relabel the terminals and nonterminals uniformly onto
their respective sets of names for the next stage. A step is valid if
the children and the surviving terminals together form an independent
set. Stop at the first invalid step.

On $\mathcal E$ the steps are valid as long as we stay within depth $R$.
Given any initial outcome in $\mathcal E$, the probability of expanding
$R$ vertices along a single branch by time $N$ is at most
\begin{equation}\label{eq:5.1}
 rk^R\frac{\big(\sum_{j<N}m_j^{-1}\big)^R}{R!}
 \le n^{-50\beta}.
\end{equation}
For a fixed branch and prescribed increasing times, each required
choice at step $j$ has conditional probability at most $1/m_j$. Summing
over the times gives the factorial in \eqref{eq:5.1}. Since
$\sum_{j<N}m_j^{-1}\le 2\beta\log n$, the left side is at most
$r(2ek/C_{\mathrm{tree}})^R$ by \eqref{eq:3.5}.

Condition the reference experiment on $\mathcal E$ and the absence of
such a branch. The conditioning event has probability at least $n^{-D}/3$.
Write $\nu_j$ for the resulting law of $B_j$.

\begin{lemma}\label{lem:5.1}
The density of $\nu_j$ with respect to $\mathcal G(n-j,m_j)$ is at
most $3n^D$. Give the $k$ children of the parent deleted at step $j$
an independent uniform ordering, and write $\mathbf i_j$ for the resulting tuple
in $U_{j+1}$. Let
\[
 K_j=\E\,\KL\big(
  \operatorname{Law}(\mathbf i_j\mid B_{j+1})\,\big\|\,
  \operatorname{Unif}\{\text{ordered distinct $k$-tuples in }U_{j+1}\}
 \big).
\]
Then
\begin{equation}\label{eq:5.2}
 \sum_{j<N}K_j\le D\log n+\log 3.
\end{equation}
Drawing $B_j$ from $\nu_j$ and then choosing a uniform terminal gives
the joint law of the graph and the parent up to $O(n^{-50\beta})$ in
total variation.
\end{lemma}

\begin{proof}
Consider one step from a graph of law $\mathcal G(n-j,m_j)$. To reverse
it, record the parent name and the injection of the surviving terminal
names into $U_{j+1}$. The $k$ unused names in $U_{j+1}$ identify the
children. Record also the bijection of the old nonterminal names onto
these $k$ names together with the new nonterminal names.

Attach the parent to the children and undo the relabeling.
This inverts the step for every finer graph and every record, preserving
independence of the coarser terminal set. To count the preimages, put
$m=m_j$, $m'=m_{j+1}$ and $h=n-j-m$. Write $g_i$ for the number of
labeled graphs at stage $i$ and $\mathsf V_i$ for validity through the
first $i$ steps. Include the ordering of the children in the record.
There are $m(m')_{m-1}h!k!=m\,m'!h!$ records. Given $\mathsf V_j$,
the input graph is uniform by induction, starting from the reference
law of $B_0$. The two relabelings give $m'!$ and $(h-k)!$ choices.
Each pair of a finer graph and a record therefore has probability
$1/(g_j\,m\,m'!\,(h-k)!\,k!)$. Summing gives
\[
 \Pp_{\mathrm{ref}}(\mathsf V_{j+1}\mid\mathsf V_j)
 =\frac{g_{j+1}\,m\,m'!\,h!}{g_j\,m\,m'!\,(h-k)!\,k!}
 =\binom hk\frac{g_{j+1}}{g_j}.
\]
Conditional on $\mathsf V_{j+1}$, the finer graph and the
record are independent and uniform.
Write $\mathsf R_j$ for the record and $\lambda_j$ for its uniform law.
In the reference experiment we may integrate out the erased matching
and the other initial data. By iteration, conditional on all steps being
valid, $(B_N,\mathsf R_{N-1},\ldots,\mathsf R_0)$ has product law
\[
 \mathcal G(n-N,m_N)\otimes\lambda_{N-1}\otimes\cdots\otimes\lambda_0.
\]
Write $\mathcal F$ for the conditioning event defining $\nu_j$
and $Z$ for the full tuple above. Since $\mathcal F\subseteq\mathsf V_N$,
\[
 \frac{\Pp_{\mathrm{ref}}(Z=z\mid\mathcal F)}
      {\Pp_{\mathrm{ref}}(Z=z\mid\mathsf V_N)}
 =\frac{\Pp_{\mathrm{ref}}(\mathcal F\mid Z=z,\mathsf V_N)}
        {\Pp_{\mathrm{ref}}(\mathcal F\mid\mathsf V_N)}
 \le 3n^D
\]
on the support of the product law. For a stage-$j$ event $B_j\in A$,
drop the restrictions after step $j$ in the numerator to get
\[
 \nu_j(A)\le 3n^D\,\Pp_{\mathrm{ref}}(B_j\in A,\mathsf V_j)
 \le 3n^D\mathcal G(n-j,m_j)(A).
\]
Reveal the records backwards from $B_N$. At step $j$ the data already
revealed determine $B_{j+1}$, and $\mathsf R_j$ determines $\mathbf i_j$. Under
$\lambda_j$ the latter tuple is uniform. Let $Z_j=(B_N,\mathsf R_{N-1},\ldots,\mathsf R_{j+1})$ and write
$\pi_j$ for the uniform tuple law. Data processing and the chain rule give
\[
 \begin{aligned}
 \E\KL(\operatorname{Law}(\mathsf R_j\mid Z_j)\|\lambda_j)
 &\ge \E\KL(\operatorname{Law}(\mathbf i_j\mid Z_j)\|\pi_j)\\
 &=K_j+I(\mathbf i_j;Z_j\mid B_{j+1}).
 \end{aligned}
\]
Summing over the records gives
\[
\begin{aligned}
 \sum_{j<N}K_j
 &\le \KL\big(\nu_N\,\big\|\,\mathcal G(n-N,m_N)\big)\\
 &\quad+\sum_{j<N}\E\,\KL\big(
 \operatorname{Law}(\mathsf R_j\mid Z_j)
 \,\big\|\,\lambda_j\big)
 \le \log(3n^D).
\end{aligned}
\]
For the last assertion, condition only on $\mathcal E$ and continue
arbitrarily after a depth failure, always choosing a uniform parent
given the graph. The extra depth condition changes the joint law by at
most \eqref{eq:5.1} in total variation. It changes the graph marginal
by at most the same amount. The triangle inequality gives the claim.
\end{proof}

\subsection{Coordinates for the boundary relation}

At a fixed stage write $B=B_j$, $m=m_j$ and $U=U_j$. For an ordered set
$S$, let $E_S$ denote coordinate inclusion. A diagonal perturbation on a few terminals
will let us solve for the boundary values in terms of the sources even
when $B$ is singular.

Order the terminal names uniformly, independently of the graph. The
first $a=J$ names form the ordered \emph{core} $A_0$. Suppose evaluation
on $A_0$ is injective on $\ker_{\Fp} B$. Among the subsets of
the core positions on which evaluation maps this kernel bijectively onto
the corresponding coordinate space, take the first in a fixed order.
Let $\Lambda$ be the $a\times a$ diagonal indicator of this subset and put
\begin{equation}\label{eq:5.3}
 B_\Lambda=B+E_{A_0}\Lambda E_{A_0}^{\top},\qquad
 W=E_U^{\top}B_\Lambda^{-1}E_U\pmod q.
\end{equation}
To see that the inverse exists, suppose $B_\Lambda z=0$ over $\Fp$.
Pairing with every vector of $\ker_{\Fp} B$
forces $z$ to vanish at the selected positions. Hence $Bz=0$ and the
choice of positions gives $z=0$. The determinant of $B_\Lambda$ is therefore
a unit modulo $q$. If evaluation on the core fails to be injective, set
$\Lambda$ to a failure symbol and $W$ to zero.

\begin{lemma}\label{lem:5.2}
Under $\nu_j$ the probability of failure in \eqref{eq:5.3} is negligible.
Except with negligible probability, every nonzero word in $K(B)$ with
$|\supp f|\le m^{3/4}$ has empirical distribution of terminal values
within $m^{-1/16}$ of uniform on $\Fp$. Both bounds are uniform in $j$.
\end{lemma}

\begin{proof}
Lemma~\ref{lem:3.3} gives regularity of every nonzero word on these
histories. For a fixed core, failure requires a nonzero word with $f=0$
and $x_{A_0}=0$. Summing \eqref{eq:3.4} over the $p^{m-a}$ possible
arrays gives $n^{C_{d,p}}p^{-a}$ before the density factor in
Lemma~\ref{lem:5.1}.

There are $\exp(O_p(m^{3/4}\log m))$ possible sources in the second
assertion. For each one, binomial tail bounds show that at most a fraction
$\exp(-c_p m^{7/8})$ of the $p^m$ value arrays violate the empirical
distribution bound. Apply \eqref{eq:3.4} to these arrays and multiply by
$3n^D$. Both estimates are negligible since $m\ge r$.
\end{proof}

Take the next $v$ names as $V$ and write $S=(A_0,V)$ in that order.
As $v$ increases, the perturbation $\Lambda_j=\Lambda$ and the
matrix $W^{(j)}=W$ stay fixed. We record
\begin{equation}\label{eq:5.4}
 C_{j,v}=(\Lambda_j,W^{(j)}_{SS}),\qquad F_j(v)=H(C_{j,v})
 \qquad(0\le v\le m_j-a).
\end{equation}
At a fixed stage we abbreviate $C_{j,v}$ to $C_v$.
For a uniform fresh terminal $i$ outside $S$, set $X_i=W_{S,i}$.

\begin{lemma}\label{lem:5.3}
At the initial stage,
\begin{equation}\label{eq:5.5}
 F_0(r-a)=O_{d,p,D}(r^2\log n).
\end{equation}
There is a constant $\gamma>0$ such that, whenever $a+v\le m_j^{3/4}$,
outside a set of values of $C_v$ of negligible probability,
\begin{equation}\label{eq:5.6}
 \max_{0\ne\lambda\in\Fp^{a+v}}
 \left|\E\big[e_p(\lambda^\top X_i)\mid C_v\big]\right|\le n^{-\gamma}.
\end{equation}
Characters of order $p$ act on vectors over $\mathbb Z/q\mathbb Z$ by
reduction modulo $p$.
\end{lemma}

\begin{proof}
Undoing the signs and permutations in the matching coordinates gives
the relation between sources $f$ and values $x$ from $\mathcal L_J$.
Adding the diagonal replaces $f_{A_0}$ by $f_{A_0}+\Lambda x_{A_0}$
and leaves the other coordinates unchanged. On success the new relation
is the graph of $W$. Thus, given the sample order and $\Lambda$, the
initial relation determines the full observation. The $r!$ possible
orders and the choices of $\Lambda$, including failure, add only
$O(r\log r+a)$ to the logarithm of the list size in
Proposition~\ref{prop:4.3}. This proves \eqref{eq:5.5}.

For \eqref{eq:5.6}, fix the graph, the core and $V$. On success,
$z=B_\Lambda^{-1}E_S\lambda$ over $\Fp$ is nonzero for $\lambda\ne0$, and
$Bz$ is supported on $S$. Symmetry gives $\lambda^\top X_i=z_i$ modulo
$p$. Let $\mathcal F_0$ be the event of core failure or a violation of
the empirical bound in Lemma~\ref{lem:5.2}. Off $\mathcal F_0$ the character average
over all terminals has modulus at most $2m^{-1/16}$ simultaneously
for every $\lambda\ne0$. Removing $b=a+v$ terminals and conditioning
on $C_v$ gives
\[
 \max_{\lambda\ne0}\big|\E[e_p(\lambda^\top X_i)\mid C_v]\big|
 \le \frac{2m^{-1/16}+b/m}{1-b/m}+\Pp(\mathcal F_0\mid C_v).
\]
Markov's inequality bounds the last term by $n^{-\alpha/8}$ outside
a set of negligible probability.
This proves~\eqref{eq:5.6} with $\gamma=\alpha/40$.
\end{proof}

\subsection{What a deleted terminal reveals}

Take $B_{j+1}$ with law $\nu_{j+1}$. In \emph{uniform sampling}, draw
the core, $V$ and $k$ more terminals in one uniform ordered sample
without replacement. In \emph{actual sampling}, draw the ordered children
from their conditional law given $B_{j+1}$, then sample the core and $V$
uniformly without replacement from their complement. Write $H_*$ for
entropy under actual sampling. Both schemes use \eqref{eq:5.3} with the
sampled core.

With $W=W^{(j+1)}$ and the extra terminals numbered in sample order,
we observe $C_{j+1,v}$ and
\begin{equation}\label{eq:5.7}
 Y=\left(\sum_{i=1}^k X_i,\ \sum_{1\le i,h\le k}W_{ih}\right).
\end{equation}
Figure~\ref{fig:deletion} shows how the two components arise when $d=3$.

\begin{figure}[!ht]
\centering
\begin{tikzpicture}[x=1cm,y=1cm,line width=.55pt,
  vertex/.style={circle,draw,fill=white,minimum size=15pt,inner sep=0pt,font=\small}]
  \foreach \shift in {0,7.4}{
    \begin{scope}[xshift=\shift cm]
      \foreach \s in {-1,1}{
        \draw (-.52+1.08*\s,-.72)--(1.08*\s,0)--(.52+1.08*\s,-.72);
      }
    \end{scope}
  }
  \draw (-1.08,0)--(0,1.04)--(1.08,0);
  \node[vertex] at (0,1.04) {$u$};
  \node[above] at (0,1.34) {$(-t,\,w_1+w_2)$};
  \node[vertex,label=left:{$(w_1,0)$}] at (-1.08,0) {$1$};
  \node[vertex,label=right:{$(w_2,0)$}] at (1.08,0) {$2$};
  \draw[->,line width=.65pt] (2.71,.39)--node[above,font=\small] {delete $u$} (4.69,.39);
  \node[vertex,label=left:{$(w_1,t)$}] at (6.32,0) {$1$};
  \node[vertex,label=right:{$(w_2,t)$}] at (8.48,0) {$2$};
  \node at (7.4,1.17) {$(B_{j+1}w)_1=(B_{j+1}w)_2=t$};
\end{tikzpicture}
\par\bigskip
\renewcommand{\arraystretch}{1.22}
$\displaystyle
\left(\begin{array}{c|cc}
 W_{SS}&X_1&X_2\\ \hline
 X_1^\top&W_{11}&W_{12}\\
 X_2^\top&W_{12}&W_{22}
\end{array}\right)
\ \xrightarrow{\ \text{sum over }1,2\ }\ 
\left(\begin{array}{c|c}
 W_{SS}& X_1+X_2\\ \hline
 (X_1+X_2)^\top&W_{11}+2W_{12}+W_{22}
\end{array}\right)$
\caption{Deleting a terminal in a cubic graph. Labels give the vertex
value and the sum over its neighbors. The parent has source
$f_u=w_1+w_2$. Both matrices use the perturbation at stage $j+1$.
Adding the two child rows and the two child columns gives the
observation $Y$ as the last column on the right.}\label{fig:deletion}
\end{figure}

\begin{lemma}\label{lem:5.4}
Uniformly for $v+a+1\le m_j$,
\begin{equation}\label{eq:5.8}
 F_j(v+1)\ge H_*(C_{j+1,v},Y)-o(1).
\end{equation}
\end{lemma}

\begin{proof}
Put the deleted parent last, drawing the core and $V$ uniformly
from the survivors. Relabeling gives the uniform sample outside the
children required for actual sampling. By Lemma~\ref{lem:5.1}, we can
couple the coarser graph and sample to their counterparts under
uniform sampling with mismatch probability
$\xi=O(n^{-50\beta})$. The observation entropy differs from $F_j(v+1)$ by
at most the binary entropy of $\xi$ plus $\xi$ times the log alphabet
size $O(m_j^2Q)$, hence by $o(1)$.

Excluding the parent increases the probability of any fixed core by a
factor at most $m_j/(m_j-a)$. On the finer side, excluding the children
costs at most $\binom{m_{j+1}}a/\binom{m_{j+1}-k}a$. Both factors are
at most two for large $n$, so failure of either core remains negligible
by Lemma~\ref{lem:5.2}.

Suppose both cores succeed. Write $u$ for the parent and $I$ for
its set of children. In the finer graph let $\mathbf1_I$ be the
indicator vector of $I$. With $u$ last, the coarser adjacency matrix is
\[
 \begin{pmatrix}
 B_{j+1}&\mathbf1_I\\ \mathbf1_I^\top&0
 \end{pmatrix}.
\]
Let $W'=W^{(j)}_{(S,u),(S,u)}$ be the observed coarser block and
extend $\Lambda_j$ by zeros to a diagonal matrix $\widehat\Lambda_j$
on $S$. Give $u$ value $-t$ and source $f_u$, with all other sources
supported on $S$. Then
\[
 \binom{x_S}{-t}=W'\binom{f_S+\widehat\Lambda_j x_S}{f_u}
\]
if and only if some $w$ satisfies
\begin{equation}\label{eq:5.9}
 B_{j+1}w=E_S f_S+t\mathbf1_I,\qquad x_S=w_S,\qquad f_u=\mathbf1_I^\top w.
\end{equation}
Indeed, applying the perturbed coarser matrix to $(w,-t)$ adds
$\widehat\Lambda_j x_S$ to the source on $S$. Conversely, apply its
inverse to the corrected source, extended by zero. The observed equation
fixes the sample values of the result, so removing the perturbation
gives~\eqref{eq:5.9}. The equation involving $W'$ uses no child
labels and works over both rings. For the relation over $\Fp$, reduce
the coefficients and solve the equation afresh.

Over $\Fp$ put $f_S=0$ and $t=0$, leaving $f_u$ free. Projecting $x_S$
onto the core gives precisely the image of $\ker_{\Fp}B_{j+1}$ there.
Since core evaluation is injective, this image determines which subsets
of the core positions give bijective evaluation and hence determines
$\Lambda_{j+1}$. Extend it by zeros to $\widehat\Lambda_{j+1}$ on $S$
and put $g=f_S+\widehat\Lambda_{j+1}x_S$ in~\eqref{eq:5.9} over
$\mathbb Z/q\mathbb Z$. With $B=B_{j+1}$ and $\Lambda=\Lambda_{j+1}$,
we have $B_\Lambda w=E_Sg+t\mathbf1_I$. The map from $(g,t)$ to
$(x_S,f_u)$ therefore has matrix
\[
 [E_S,\mathbf1_I]^\top B_\Lambda^{-1}[E_S,\mathbf1_I]
 =
 \begin{pmatrix}
 W_{SS}&\sum_i X_i\\
 (\sum_i X_i)^\top&\sum_{i,h} W_{ih}
 \end{pmatrix}.
\]
The upper left block, the last column and $\Lambda_{j+1}$ recover
$(C_{j+1,v},Y)$ from the coarser observation whenever both cores succeed.
The two failure events contribute $o(1)$ to the conditional entropy
by the same alphabet bound, proving
\eqref{eq:5.8}.
\end{proof}

\section{Sums of columns over a prime power}\label{sec:6}

A column uniform on the subgroup $p(\mathbb Z/q\mathbb Z)^b$ gains no
entropy when we add an independent copy. In this example the obstruction
is visible modulo $p$. For the column sum in~\eqref{eq:5.7} we have
Fourier estimates only at this first digit. They suffice, provided we
also account for the dependence among the columns.

\begin{lemma}\label{lem:6.1}
Fix a prime $p$ and an integer $k\ge 2$. Let $J=\lceil(\log n)^2\rceil$,
$q=p^J$ and $b\ge n^{c_0}$ for some fixed $c_0>0$. Suppose that
$X_1,\ldots,X_k$ in $(\mathbb Z/q\mathbb Z)^b$ have the same conditional
law given $C$. Put
\begin{equation}\label{eq:6.1}
\begin{aligned}
 X_\Sigma&=\sum_{i=1}^k X_i,\qquad h=H(X_1\mid C),\\
 T_X&=kh-H(X_1,\ldots,X_k\mid C),\\
 G&=H(X_\Sigma\mid C)-h+T_X.
\end{aligned}
\end{equation}
Both $T_X$ and $G$ are nonnegative. Assume that, except on a set of
values of $C$ of probability $o(1)$, every nontrivial Fourier coefficient
of the conditional law of $X_1\bmod p$ has modulus at most $n^{-\gamma}$
for some fixed $\gamma>0$. Then
\begin{equation}\label{eq:6.2}
 G+T_X=o(\log n)\quad\Longrightarrow\quad h=(1-o(1))b\log q.
\end{equation}
In particular, if $h\le \tfrac12 b\log q$, then $G+T_X\ge\eta\log n$
for some fixed $\eta>0$ and all sufficiently large $n$. A common bound
tending to zero on the exceptional probability makes this conclusion
uniform.
\end{lemma}

\begin{proof}
It suffices to treat two columns. Put $S=X_1+X_2$ and
$R=(X_3,\ldots,X_k)$. Subadditivity gives
$T_X\ge I(X_1;X_2\mid C)$. Given $R$, either sum $S$ or $X_\Sigma$
determines the other, so
\[
 \begin{aligned}
 G&=(k-1)h-H(X_2,R\mid X_\Sigma,C)\\
  &=(k-1)h-H(R\mid X_\Sigma,C)-H(X_2\mid S,R,C)\\
  &\ge h-H(X_2\mid S,C)=I(S;X_2\mid C).
 \end{aligned}
\]
Both bounds are equalities for $k=2$. From now on take $k=2$, so
$T_X=I(X_1;X_2\mid C)$ and $G=I(X_\Sigma;X_2\mid C)$. In particular
$H(X_\Sigma\mid C)=h+G-T_X$.

\smallskip
\noindent\textit{The first digit.}
Reduce $X_1,X_2,X_\Sigma$ modulo $p$, denoting the results by
$\bar X_1,\bar X_2,\overline{X_\Sigma}$. Put $h_0=H(\bar X_1\mid C)$. Data processing gives
\[
 T_0=I(\bar X_1;\bar X_2\mid C)\le T_X,\qquad G_0=I(\overline{X_\Sigma};\bar X_2\mid C)\le G.
\]
Since $\overline{X_\Sigma}=\bar X_1+\bar X_2$, we have $H(\overline{X_\Sigma}\mid C)=h_0+G_0-T_0$.

Let $P$ be the law of $(C,\bar X_1,\bar X_2)$. Under a second law $P_0$ keep the
distribution of $C$ and draw $\bar X_1,\bar X_2$ independently from their common
conditional law $\mu$ given $C$. Then $\KL(P\|P_0)=T_0$. Denote by
$\sigma$ the conditional law of $\overline{X_\Sigma}=\bar X_1+\bar X_2$ under $P$. The weight
\[
 Z_*=\sqrt{\frac{\sigma(\overline{X_\Sigma})}{\mu(\bar X_1)}}
\]
is positive $P$-almost surely and
$\E_P\log Z_*=(T_0-G_0)/2$. Set $Z_*=0$ when $\mu(\bar X_1)=0$.
Under $P_0$, fixing $C$ and $\bar X_2$ and applying Cauchy--Schwarz to the
sum over $\bar X_1$ gives $\E_{P_0}[Z_*\mid C,\bar X_2]\le 1$.

Fix $0<\epsilon<1$. We estimate the mass of the atoms with
$-\log\mu(x)\le t_0=(1-\epsilon)b\log p$. Write $\mathcal S$ for this
set, which depends on $C$. Whenever the Fourier bound holds,
\begin{equation}\label{eq:6.3}
 \E_{P_0}\big[\mathbf 1_{\{\bar X_1\in\mathcal S\}}Z_*\mid C\big]
 \le p^{-\epsilon b/2}+n^{-\gamma}.
\end{equation}
To check this, put $f=\mathbf1_{\mathcal S}\sqrt\mu$,
$g=\sqrt\sigma$, and $(Tg)(x)=\sum_y\mu(y)g(x+y)$.
The left side equals $\langle f,Tg\rangle$ for counting measure.
The constant Fourier mode has eigenvalue one, and every other
eigenvalue has modulus at most $n^{-\gamma}$. Hence
\[
 \langle f,Tg\rangle
 \le p^{-b}\Big(\sum_x f(x)\Big)\Big(\sum_x g(x)\Big)
       +n^{-\gamma}\|f\|_2\|g\|_2
 \le \sqrt{|\mathcal S|/p^b}+n^{-\gamma}.
\]
Now $|\mathcal S|\le e^{t_0}$.
Let $\mathcal D_0$ be the event that the Fourier bound holds and $\bar X_1\in\mathcal S$.
Take $\lambda=(\gamma/2)\log n$. By~\eqref{eq:6.3},
\[
 \E_{P_0}\big[Z_*\exp(\lambda\mathbf 1_{\mathcal D_0})\big]
 \le 1+e^\lambda\big(p^{-\epsilon b/2}+n^{-\gamma}\big)\le 2
\]
for large $n$. Since $P_0$ uses the product of the two conditional
marginals of $P$, we have $P\ll P_0$. Write $r_0=dP/dP_0$. For any nonnegative
$P_0$-integrable $F$ positive $P$-almost surely, Jensen's inequality gives
\[
 \E_P\log F-T_0=\E_P\log(F/r_0)
 \le\log\E_{P_0}\big[F\mathbf1_{\{r_0>0\}}\big]\le\log\E_{P_0}F.
\]
With
$F=Z_*\exp(\lambda\mathbf 1_{\mathcal D_0})$, this yields
\[
 \lambda P(\mathcal D_0)\le T_0+\tfrac12(G_0-T_0)+\log 2
 \le \tfrac12(T_X+G)+\log 2.
\]
If the Fourier bound fails with probability $\xi$, then
$-\log\mu(\bar X_1)>t_0$ with probability at least $1-\xi-P(\mathcal D_0)$. Consequently
\begin{equation}\label{eq:6.4}
 h_0\ge t_0\left(1-\xi-\frac{(T_X+G)/2+\log 2}{\lambda}\right).
\end{equation}

\smallskip
\noindent\textit{From sums to differences.}
For the higher digits we need a difference of conditionally independent
copies. To pass from the sum $X_\Sigma$ to this difference we use the argument
of the weak entropic Balog--Szemer\'edi--Gowers lemma
\cite[Lemma~3.3]{Tao}.

Given $(C,X_2)$, draw $V,W$ independently from the conditional law of
$X_1$. Each of the pairs $(V,W)$ and $(V+X_2,W+X_2)$ determines $V-W$.
Together they determine $(V,W,X_2)$. Their mutual information given $C$
therefore bounds $H(V-W\mid C)$ from above, giving
\[
 \begin{aligned}
 H(V-W\mid C)
 &\le H(V,W\mid C)+H(V+X_2,W+X_2\mid C)\\
 &\hspace{2em}{}-H(V,W,X_2\mid C)\\
 &\le 2h+2(h+G-T_X)-(3h-2T_X)=h+2G.
 \end{aligned}
\]
Here both sums have the conditional law of $X_\Sigma$ given $C$, and conditional
independence gives $H(V,W,X_2\mid C)=h+2H(X_1\mid C,X_2)=3h-2T_X$.

\smallskip
\noindent\textit{Higher digits.}
Fix $(C,X_2)$, take a third independent copy $Z$ with the same law as $V,W$,
and use entropies at this fixed value. For $a\in\mathbb Z$, put
\[
 \Delta(a)=H(V-aW)-H(V)=I(W;V-aW).
\]
Averaging over $(C,X_2)$ and using the preceding difference estimate,
\[
 \begin{aligned}
 \E\Delta(1)&=H(V-W\mid C,X_2)-H(X_1\mid C,X_2)\\
 &\le H(V-W\mid C)-h+T_X\le 2G+T_X.
 \end{aligned}
\]
For all integers $a,a'$ we have
\begin{equation}\label{eq:6.5}
 \Delta(a+1)\le\Delta(a)+2\Delta(1),\qquad
 \Delta(aa')\le\Delta(a)+\Delta(a').
\end{equation}
The pair $(V-aW-Z,Z-W)$ has sum $V-(a+1)W$. Given this sum, its
entropy is at least $H(Z)$, as seen by conditioning further on $V,W$.
Also,
\[
 H(V-aW-Z)-H(V-aW)
 =I(Z;V-aW-Z)\le I(Z;V-Z)=\Delta(1).
\]
Subadditivity and $H(Z-W)=H(Z)+\Delta(1)$ prove the first inequality.
For the second, the pair $(V-aZ,a(Z-a'W))$ has sum $V-aa'W$.
Conditioning also on $V,W$ leaves a translate of $(-aZ,aZ)$.
Thus the entropy of the pair given its sum is at least $H(aZ)$, and
\[
 H(a(Z-a'W))-H(aZ)=I(W;a(Z-a'W))\le\Delta(a').
\]
This proves~\eqref{eq:6.5} even for noninvertible multipliers. In
particular $\Delta(p)\le(2p-1)\Delta(1)$, so
$\Delta(p^i)\le (1+2p\,i)\Delta(1)$ for every $i\ge 0$.
The bound $\Delta(p^i)\ll_p(i+1)\Delta(1)$ also follows from the
estimate for sums of dilates due to Gowers, Green, Manners and
Tao~\cite[Lemma~A.3(ii)]{GGMT26}. At each fixed value of $(C,X_2)$,
$V$ and $W$ are independent copies, so their entropic Ruzsa distance
is $\Delta(1)$.

Write $V_i=V\bmod p^i$, with $V_0=0$. For $0\le i<J$ we claim
\begin{equation}\label{eq:6.6}
 H(V_{i+1})-H(V_i)\ge H(V_1)-\Delta(p^i).
\end{equation}
Put $V_{i+1}'=(V-p^iW)\bmod p^{i+1}$. Its first $i$ digits agree with
those of $V$. Given $V$, the next digit is a translate of $-W\bmod p$.
Given $W$, $V_{i+1}'$ is a translate of $V_{i+1}$. Thus
\[
 \begin{aligned}
 H(V_{i+1}')-H(V_i)
 &=H(V_{i+1}'\mid V_i)\ge H(V_{i+1}'\mid V)=H(V_1),\\
 H(V_{i+1}')-H(V_{i+1})
 &=I(W;V_{i+1}')\le I(W;V-p^iW)=\Delta(p^i).
 \end{aligned}
\]
Sum~\eqref{eq:6.6} over $i$ and average over $(C,X_2)$. The left side
averages to $H(X_1\mid C,X_2)=h-T_X$, and the average of $H(V_1)$ is
$H(\bar X_1\mid C,X_2)\ge h_0-T_X$. Bounding each $\Delta(p^i)$ by
$(1+2p(J-1))\Delta(1)$, we obtain
\begin{equation}\label{eq:6.7}
 h\ge Jh_0-(J-1)T_X-J\big(1+2p(J-1)\big)(2G+T_X).
\end{equation}
When $G+T_X=o(\log n)$, \eqref{eq:6.4} gives
$h_0\ge (1-\epsilon-o(1))b\log p$. The error in~\eqref{eq:6.7}
is $o(b\log q)$ since $J\log n=o(b)$. Letting $\epsilon$ tend to zero
proves~\eqref{eq:6.2}. More quantitatively, take $\epsilon=1/4$.
If $G+T_X\le(\gamma/10)\log n$, the same bounds give
$h\ge(27/40-o(1))b\log q$ uniformly, so we may take $\eta=\gamma/10$.
\end{proof}

\section{Entropy across a deletion}\label{sec:7}

By Lemma~\ref{lem:5.4} we may work at the finer stage $j+1$.
We suppress the stage index, writing $C_v=C_{j+1,v}$ and
$F(v)=F_{j+1}(v)$. Until Proposition~\ref{prop:7.3} all sampling is
uniform. We use a fresh terminal when $a+v<m$ and a tuple of $k$ when
$a+v+k\le m$. Index the extra terminals in sample order as
in~\eqref{eq:5.7} and write
\[
 X_i=W_{S,i},\qquad D_i=W_{ii},\qquad Z_i=(X_i,D_i),\qquad
 R_{\mathrm{off}}=(W_{ih})_{1\le i<h\le k}.
\]
Thus $Y=(X_\Sigma,D_\Sigma)$, where
\[
 X_\Sigma=\sum_i X_i,\qquad D_\Sigma=\sum_i D_i+2\sum_{i<h}W_{ih}.
\]
Bold letters denote tuples, as in $\mathbf Z=(Z_1,\ldots,Z_k)$,
and a subscript $-i$ omits the $i$th term. Given $C_v$, the $Z_i$
are exchangeable. Adjoining terminal $i$ to the block reveals exactly
$Z_i$, so
\[
 f(v)=F(v+1)-F(v)=H(Z_i\mid C_v),\qquad
 g(v)=H(X_i\mid C_v).
\]
Use $T_X(v)$ and $G(v)$ for the quantities in \eqref{eq:6.1} with
$C=C_v$ and $h=g(v)$.

\subsection{Column entropy per position}

Remove from $C_v$ the $v$ diagonal entries outside the core and denote
the resulting observation by $\bar C_v$. Set $\bar F(v)=H(\bar C_v)$ and
\[
 t(v)=\bar F(v+1)-\bar F(v)=H(X_i\mid\bar C_v),\qquad
 \rho(v)=\frac{t(v)}v\quad(v\ge1).
\]
The denominator $v$ counts the positions outside the core.
Only these positions can be exchanged with a fresh terminal
without changing the core. Each omitted entry has entropy at most $Q$, whence
\begin{equation}\label{eq:7.1}
 0\le F(v)-\bar F(v)\le vQ,\qquad
 g(v)\le t(v),\qquad f(v)\le t(v)+Q.
\end{equation}
Extend $F$ and $\bar F$ constantly beyond $m-a$. Thus $f(v)$, $t(v)$
and $\rho(v)$ are zero for $v\ge m-a$.

\begin{lemma}\label{lem:7.1}
The sequence $\rho(v)$ is nonincreasing. For every $v\ge1$ the quantity
\begin{equation}\label{eq:7.2}
 E(v)=\binom{k}{2}\rho(v)+kf(v)-\sum_{i=0}^{k-1}f(v+i)
\end{equation}
is nonnegative. If $v+a+k\le m$, set $T_Z=kf(v)-H(\mathbf Z\mid C_v)$.
Then
\begin{equation}\label{eq:7.3}
 T_X(v)\le T_Z,\qquad
 T_Z+I(\mathbf D;R_{\mathrm{off}}\mid C_v,\mathbf X)\le E(v).
\end{equation}
\end{lemma}

\begin{proof}
With two fresh positions available, let
$e(v)=H(W_{12}\mid\bar C_v,X_1,X_2)$. Dropping one sampled
position gives $e(v)\le e(v-1)$ for $v\ge1$.

Consider one of the $v$ entries of $X_2$ outside the core. Given
$\bar C_v$ and all the other entries of $X_2$, its conditional entropy
is exactly $e(v-1)$. Indeed, move its index out of the block and
regard it and terminal $2$ as the two fresh positions. What remains
is the smaller block and the two columns restricted to it. Neither
of the two diagonal entries is present. This is why we removed the
diagonal in defining $t$. Each of the $v$ entries thus contributes
at least $e(v-1)$ in the chain rule for $t(v)$, giving
$e(v)\le e(v-1)\le \rho(v)$. Adjoining position $1$ before position
$2$ now gives
\[
 t(v+1)=H(X_2\mid\bar C_v,X_1)+e(v)
 \le t(v)+\rho(v)=(v+1)\rho(v).
\]
This proves the monotonicity, including the zero extension.

Keeping the diagonals in the same calculation yields
\[
 f(v+1)-f(v)
 =H(W_{12}\mid C_v,Z_1,Z_2)-I(Z_1;Z_2\mid C_v)
 \le \rho(v).
\]
When fewer than two positions remain, the left side is nonpositive.
Thus $f(v+i)-f(v)\le i\rho(v)$ for all $i\ge0$, and summing over
$i<k$ gives $E(v)\ge0$.

When all $k$ positions are available, the enlarged block reveals
$\mathbf Z$ and $R_{\mathrm{off}}$ in addition to $C_v$. Hence
$\sum_{i=0}^{k-1}f(v+i)=H(\mathbf Z,R_{\mathrm{off}}\mid C_v)$, and
\[
 \begin{aligned}
 E(v)&=T_Z+\left[\binom{k}{2}\rho(v)-H(R_{\mathrm{off}}\mid C_v,\mathbf X)\right]\\
     &\qquad + I(\mathbf D;R_{\mathrm{off}}\mid C_v,\mathbf X).
 \end{aligned}
\]
The bracket is nonnegative by subadditivity, since each entry of
$R_{\mathrm{off}}$ has conditional entropy at most $e(v)$. The quantity $T_Z$ is the average over $C_v$
of the relative entropy of the conditional joint law of the $Z_i$
with respect to the product of its marginals. Projecting each $Z_i$ onto $X_i$
gives $T_X(v)\le T_Z$.
\end{proof}

\subsection{The diagonal of the sum}

Compare $Z_i$ and $Y$ on the same sample. Write $w(B)$ for the negative logarithm of the conditional
probability of the observed value of $B$ given $C_v$ under uniform
sampling. In $w(B\mid A)$ we also condition on $A$. Put
\[
 \Gamma=H(Y\mid C_v)-f(v)+2E(v).
\]

\begin{lemma}\label{lem:7.2}
For $v\ge1$ and $v+a+k\le m$,
\begin{equation}\label{eq:7.4}
 \Gamma\ge G(v),\qquad
 \E\big|w(Z_i)-w(Y)\big|\le\Gamma+2E(v)+8
 \quad(1\le i\le k).
\end{equation}
\end{lemma}

\begin{proof}
The other columns and the entries of $R_{\mathrm{off}}$ reveal at most $E(v)$
about the missing diagonal entry given $X_i$ and $C_v$. Indeed,
\begin{equation}\label{eq:7.5}
 I(D_i;\mathbf Z_{-i},R_{\mathrm{off}}\mid X_i,C_v)
 \le T_Z+I(\mathbf D;R_{\mathrm{off}}\mid\mathbf X,C_v)\le E(v).
\end{equation}
The term for $\mathbf Z_{-i}$ alone is at most
$I(Z_i;\mathbf Z_{-i}\mid C_v)\le T_Z$. The term for $R_{\mathrm{off}}$
is the last summand in the chain rule for
$I(\mathbf D;R_{\mathrm{off}}\mid\mathbf X,C_v)$ when $D_i$ comes last.
Given $\mathbf X,\mathbf D_{-i},R_{\mathrm{off}}$, the scalar $D_\Sigma$ is a translate
of $D_i$. In particular,
\[
 H(D_\Sigma\mid X_\Sigma,C_v)
 \ge H(D_i\mid\mathbf X,\mathbf D_{-i},R_{\mathrm{off}},C_v)
 \ge H(D_i\mid X_i,C_v)-E(v).
\]
Adding $H(X_\Sigma\mid C_v)=g(v)+G(v)-T_X(v)$ and using \eqref{eq:7.3}
gives $\Gamma\ge G(v)$.

For a log likelihood ratio $L=\log(P/R)$ evaluated under $P$,
$P(L<-x)\le e^{-x}$ for $x>0$. Integration gives
$\E_P L_-\le1$ and $\E_P L_+\le\KL(P\|R)+1$.
Suppose $B,B'$ are functions of $A'$ and $T'$ is a translate of
$T$ given $A'$. In the identity
\[
 \begin{aligned}
 w(T\mid B)-w(T'\mid B')
 &=\big[w(T\mid B)-w(T\mid A')\big]\\
 &\quad+\big[w(T'\mid A')-w(T'\mid B')\big],
 \end{aligned}
\]
the middle terms cancel by translation. The first bracket is a log
likelihood ratio and the second is the negative of one. Hence
\[
 \E\big(w(T\mid B)-w(T'\mid B')\big)_+
 \le I(T;A'\mid B,C_v)+2.
\]
For $X_i,X_\Sigma$ take $A'=\mathbf X_{-i}$ and $B,B'$ constant.
For $D_i,D_\Sigma$ take $A'=(\mathbf X,\mathbf D_{-i},R_{\mathrm{off}})$ and
$(B,B')=(X_i,X_\Sigma)$. Using~\eqref{eq:7.5} in the second case gives
\[
 \begin{aligned}
 \E(w(X_i)-w(X_\Sigma))_+&\le T_X(v)+2,\\
 \E(w(D_i\mid X_i)-w(D_\Sigma\mid X_\Sigma))_+&\le E(v)+2.
 \end{aligned}
\]
By the chain rule and~\eqref{eq:7.3},
$\E(w(Z_i)-w(Y))_+\le2E(v)+4$.
Since $\E(w(Z_i)-w(Y))=2E(v)-\Gamma$, the identity
$|x|=2x_+-x$ gives the second bound in \eqref{eq:7.4}.
\end{proof}

\subsection{The law of the children}

Return to the deletion from stage $j$ to stage $j+1$ and abbreviate
$m=m_{j+1}$ and $K=K_j$. On the finer graph we use a star for actual
sampling and no star for uniform sampling, as in Section~\ref{sec:5}.
Both experiments have the same graph law and sample the core and $V$
in the same way given the graph and the ordered children. On this
whole sample space the relative entropy of the actual law from the
uniform law is therefore $K$.

\begin{proposition}\label{prop:7.3}
For $a+1\le v\le m_j-a-1$,
\begin{equation}\label{eq:7.6}
 \begin{aligned}
 F_j(v+1)-F_{j+1}(v+1)
 &\ge \tfrac12 G_{j+1}(v)\\
 &\quad-C_k\left(E_{j+1}(v)+1+vQK_j
       +\frac{(a+1)v^2Q}{m_{j+1}}\sqrt{K_j}\right).
 \end{aligned}
\end{equation}
Here $G_{j+1}$ and $E_{j+1}$ refer to uniform sampling.
\end{proposition}

\begin{proof}
Given the graph, take a maximal coupling of the two ordered tuples
of children. By Pinsker's inequality and Jensen's inequality, the
probability that they differ, averaged over the graph, is at most
$\sqrt{K/2}$. Pair off the two set differences and transpose the
members of each pair. Applying this permutation to the sampled core
and $V$ couples the two samples from the respective complements.
Let $s_0$ be the number of transpositions. Conditional on the two
tuples, at most $s_0$ of the $m-k$ available names move. Hence
\[
 \Pp(\text{core changes})\le\frac{a\,\E s_0}{m-k},\qquad
 \Pp(V\text{ changes})\le\frac{v\,\E s_0}{m-k},\qquad
 \E s_0\le k\sqrt{K/2}.
\]
At most $k$ positions can change.
If the core agrees, we can recover one observation $C_v$ from the
other by specifying the changed positions and at most $k$ rows and
columns. This costs $O_k(vQ)$ since $v\ge a+1$. When the core changes
we may have to specify the entire observation, at cost $O_k(v^2Q)$.
Allowing a constant for indicating which case occurs, we obtain
\begin{equation}\label{eq:7.7}
 H_*(C_v)\ge F(v)-O_k\left(1+\frac{(a+1)v^2Q}{m}\sqrt K\right).
\end{equation}

Write $P_*$ and $P$ for the actual and uniform laws. Given the
graph, every admissible ordered sample has positive probability
under $P$, so $P_*\ll P$. Computing $w(Y)$ under $P$ gives
\[
 \E_*w(Y)-H_*(Y\mid C_v)
 =\E_*\KL\big(P_*(Y\mid C_v)\|P(Y\mid C_v)\big)\le K
\]
by the chain rule and data processing.
Clip $w(Y)$ and $w(Z_i)$ from above at $L_0=10(v+a+2)Q$ and denote
the clipped quantities by hats. Under uniform sampling each tail at
$x\ge L_0$ is bounded by $q^{a+v+1}e^{-x}$, so clipping reduces each
expectation by $o(1)$.

We center the clipped information using all the terminals outside
$S=(A_0,V)$. For each one we use the same conditional law of a fresh
column. Define
\[
 \begin{aligned}
 \sigma_{C_v}(z)&=-\log\max\{e^{-L_0},P(Z_1=z\mid C_v)\},\\
 \bar w&=\frac1{m-a-v}\sum_{t\in U_{j+1}\setminus S}
                  \sigma_{C_v}\big((W_{S,t},W_{tt})\big).
 \end{aligned}
\]
The sum includes all $k$ children. Thus $\bar w$ depends only on the
graph, core and $V$. Under uniform sampling, conditional on these
data, it is the mean of $\widehat w(Z_1)$. We have
\[
 \E\big|\widehat w(Z_1)-\bar w\big|
 \le \E\big|\widehat w(Z_1)-\widehat w(Z_2)\big|
 \le 2\big(\Gamma+2E(v)+8\big).
\]
Jensen's inequality gives the first bound with a second
terminal drawn with replacement. Removing the possibility of a
repeat can only increase the expectation, as a repeat contributes
zero. For the second bound compare both terms to $\widehat w(Y)$
using Lemma~\ref{lem:7.2}. Thus the difference
$h'=\widehat w(Y)-\bar w$ satisfies
\[
 |h'|\le L_0,\qquad \E|h'|\le 3\big(\Gamma+2E(v)+8\big).
\]

The change of sampling law costs at most
\begin{equation}\label{eq:7.8}
 \E h'-\E_*h'\le \tfrac16\E|h'|+3eL_0K.
\end{equation}
For $0<\lambda\le1$ the variational inequality and
$e^x\le 1+x+ex^2/2$ for $|x|\le1$ give
\[
 \begin{aligned}
 -\frac{\lambda}{L_0}\E_*h'
 &\le K+\log\E e^{-\lambda h'/L_0}\\
 &\le K-\frac{\lambda}{L_0}\E h'
        +\frac{e\lambda^2}{2L_0}\E|h'|.
 \end{aligned}
\]
Since $(h')^2\le L_0|h'|$, taking $\lambda=1/(3e)$ proves~\eqref{eq:7.8}.
The coupling leaves $\bar w$ unchanged whenever the core and $V$ agree,
so $|\E_*\bar w-\E\bar w|=O_k(L_0v\sqrt K/m)$. We also have
\[
 \begin{aligned}
 H_*(Y\mid C_v)
 &\ge \E_*\widehat w(Y)-K=\E_*h'+\E_*\bar w-K,\\
 \E h'+\E \bar w&=\E\widehat w(Y)=H(Y\mid C_v)-o(1).
 \end{aligned}
\]
Only the uniform law needs a tail estimate. Substituting~\eqref{eq:7.8}
and the bound on $\E|h'|$ yields
\[
 \begin{aligned}
 H_*(Y\mid C_v)
 &\ge H(Y\mid C_v)-\tfrac12\big(\Gamma+2E(v)+8\big)
       -O_k\left(1+vQK+\frac{v^2Q}{m}\sqrt K\right)\\
 &\ge f(v)+\tfrac12 G(v)
       -O_k\left(E(v)+1+vQK+\frac{v^2Q}{m}\sqrt K\right).
 \end{aligned}
\]
For the last inequality we used
\[
 H(Y\mid C_v)-\tfrac12\big(\Gamma+2E(v)+8\big)
 =f(v)+\tfrac12\Gamma-3E(v)-4,\qquad \Gamma\ge G(v).
\]
Add \eqref{eq:7.7} and apply Lemma~\ref{lem:5.4}, recalling that
$F(v)+f(v)=F_{j+1}(v+1)$.
\end{proof}

\begin{remark}\label{rem:7.4}
A direct continuity bound for the entropy of $Y$ would cost
$O_k(vQ\sqrt{K_j})$, too much to sum over the deletions.
Subtracting $\bar w$ lets us apply \eqref{eq:7.8} to a difference
controlled by Lemma~\ref{lem:7.2}. The resulting term $vQK_j$ is
linear in the relative entropy.
\end{remark}

\section{Growing the sample}\label{sec:8}

For a column of low entropy, Lemma~\ref{lem:6.1} gives a lower bound
on $G+T_X$. By~\eqref{eq:7.3} we can replace $T_X$ by $E$, but
in~\eqref{eq:7.6} the coefficient of $E$ is negative. The cubic case
suggests how to use this term. At any fixed stage put
$\delta_v=f(v)-t(v)$. When $k=2$, \eqref{eq:7.2} reads
\[
 E(v)=\rho(v)+f(v)-f(v+1)
     =(v+1)\big(\rho(v)-\rho(v+1)\big)+\delta_v-\delta_{v+1}.
\]
Apart from the difference due to the diagonal, a large $E(v)$ means
that the entropy per position drops as we enlarge the sample.
We increase the sampling scale at each deletion and average over
sample sizes so that the diagonal differences can be summed by parts.

\subsection{The initial interval}
At stage $j_0=\lceil r^{3/2}\rceil$ there are already
$r+(k-1)j_0$ terminals, enough for a sample of order $r$ to occupy
a vanishing fraction of them. For $0\le j<j_0$ average~\eqref{eq:7.6}
over the integers $r/4\le v\le r/2$. At each finer stage the average of
$E(v)$ over this interval is $O_k(Q)$. Indeed,
$\rho(v)\le(v+a)Q/v$, and in summing $f(v)-f(v+i)$ over $v$,
at most $i$ positive terms of size $O(rQ)$ remain after cancellation.

Since $m_j=r+(k-1)j$, Cauchy--Schwarz and~\eqref{eq:5.2} give
\begin{equation}\label{eq:8.1}
 \sum_{j<N}\frac{\sqrt{K_j}}{m_{j+1}}
 \le \left(\sum_{j<N}K_j\right)^{1/2}
     \left(\sum_{j<N}m_{j+1}^{-2}\right)^{1/2}
 =O_{d,D}\left(\sqrt{\frac{\log n}{r}}\right).
\end{equation}
The sum of the averaged errors in~\eqref{eq:7.6}, including $E$, is
therefore
\[
 O_{d,D}\left(j_0Q+rQ\log n+(a+1)r^2Q\sqrt{\frac{\log n}{r}}\right)
 =o(r^2).
\]
Discard the nonnegative $G$ terms and telescope in $j$.
By~\eqref{eq:5.5}, $F_0(v+1)\le F_0(r-a)=O(r^2\log n)$ throughout
the interval. For some $v$ in it we thus have
\begin{equation}\label{eq:8.2}
                    F_{j_0}(v+1)=O(r^2\log n).
\end{equation}

\subsection{Averaging over the sample size}
For now fix the stage and omit its subscript. With the constant
extensions from Section~\ref{sec:7}, put $b_v=\binom{v+1}{2}$ and
\[
 \mathcal B(v)=\frac{F(v+1)}{b_v},\qquad
 \overline{\mathcal B}(v)=\frac{\bar F(v+1)}{b_v}
 =\frac{\bar F(1)+\sum_{i=1}^v i\rho(i)}{b_v}
 \qquad(v\ge1).
\]
The last expression is a weighted mean of the decreasing sequence
$\rho(i)$ plus $\bar F(1)/b_v$. Hence, by~\eqref{eq:7.1},
\begin{equation}\label{eq:8.3}
 \overline{\mathcal B}\ \text{is nonincreasing},\qquad
 \rho(v)\le\overline{\mathcal B}(v)\le\mathcal B(v)
       \le\overline{\mathcal B}(v)+2Q/v .
\end{equation}

Fix $\tau=10$ and let $Z$ have tail $\Pp(Z\ge z)=z^{-\tau}$ for
$z\ge1$. At scale $u\ge r$ we average over the random index
$\lfloor uZ\rfloor$, using the constant extensions of the entropies
when the index exceeds $m-a$. Write
\begin{equation}\label{eq:8.4}
 \begin{aligned}
 w_v(u)&=\Pp(\lfloor uZ\rfloor=v),\qquad
 \Phi(u)=\E\mathcal B(\lfloor uZ\rfloor),\\
 \mathcal D(u)&=\sum_{i\ge\lfloor u\rfloor}(u/i)^\tau
                       \big(\rho(i)-\rho(i+1)\big).
 \end{aligned}
\end{equation}
Define $\bar\Phi$ using $\overline{\mathcal B}$ in place of $\mathcal B$.
The point in~\eqref{eq:8.2} lies to the left of $r$, so~\eqref{eq:8.3}
gives $\Phi_{j_0}(r)=O(\log n)$.

\begin{lemma}\label{lem:8.1}
There are constants $C_k,c>0$, independent of the stage and of $u\ge r$,
such that for every fixed $M_0>0$ and all sufficiently large $n$,
\begin{align}
 \sum_{v\ge\lfloor u\rfloor}\frac{w_v(u)}{b_v}E(v)
   &\le C_k\frac{\mathcal D(u)}{u^2}+O_k(Q/u^3),\label{eq:8.5}\\
 \Phi(u)-\Phi\big(\sqrt{u^2+M_0}\big)
   &\ge cM_0\frac{\mathcal D(u)}{u^2}-O(M_0Q/u^3).\label{eq:8.6}
\end{align}
\end{lemma}

\begin{proof}
Put $v_0=\lfloor u\rfloor$. Expanding~\eqref{eq:7.2} gives
\begin{equation}\label{eq:8.7}
 E(v)=\sum_{h=0}^{k-2}(k-1-h)
      \big[\rho(v)+f(v+h)-f(v+h+1)\big].
\end{equation}
For $v\ge v_0$ we have
$w_v(u)=\tau u^\tau\int_{\max\{u,v\}}^{v+1} x^{-\tau-1}\,dx$.
Since $b_v\ge v^2/2$,
\begin{equation}\label{eq:8.8}
 0\le \frac{w_v(u)}{b_v}\le c_v:=2\tau u^\tau v^{-\tau-3},
 \qquad 0\le c_v-c_{v+1}\le C u^\tau v^{-\tau-4}.
\end{equation}
Lemma~\ref{lem:7.1} gives $E(v)\ge0$, so we may bound the entire
sum in~\eqref{eq:8.5} by $\sum_{v\ge v_0}c_v E(v)$ before splitting
the brackets in~\eqref{eq:8.7}.

Replace $f(v)$ by $t(v)=v\rho(v)$ in~\eqref{eq:8.7}. With $w=v+h$,
the bracket becomes
\[
 \rho(v)-\rho(w)+(w+1)\big(\rho(w)-\rho(w+1)\big)
 \le (v+k+1)\sum_{i=v}^{v+k-1}\big(\rho(i)-\rho(i+1)\big).
\]
For $v\le i<v+k$, \eqref{eq:8.8} gives
$c_v(v+k+1)\le C_k u^{-2}(u/i)^\tau$. Each difference occurs for
at most $k$ values of $v$, giving a total of $O_k(\mathcal D(u)/u^2)$.

For the diagonal terms write $R(v)=F(v)-\bar F(v)$.
By~\eqref{eq:7.1}, $0\le R(v)\le vQ$ and
$\delta_v=R(v+1)-R(v)\le Q$. This one-sided estimate suffices, since
\[
 \sum_{i=v}^{2v}|\delta_i|
 =2\sum_{i=v}^{2v}(\delta_i)_++R(v)-R(2v+1)
 \le (3v+2)Q.
\]
For fixed $0\le h\le k-2$,
\[
 \begin{aligned}
 \sum_{v\ge v_0}c_v(\delta_{v+h}-\delta_{v+h+1})
  &=c_{v_0}\delta_{v_0+h}
      +\sum_{v>v_0}(c_v-c_{v-1})\delta_{v+h}\\
  &\le C_k Q/u^3.
 \end{aligned}
\]
The endpoint term is at most $c_{v_0}Q$. For the other terms,
on a dyadic interval starting at $V\ge v_0$, \eqref{eq:8.8} gives
\[
 \sum_{V<v\le2V}(c_{v-1}-c_v)|\delta_{v+h}|
 \le Cu^\tau V^{-\tau-4}\sum_{i=V+h}^{2(V+h)}|\delta_i|
 \le C_k u^\tau V^{-\tau-3}Q.
\]
Summing over $V=2^jv_0$, $j\ge0$, proves~\eqref{eq:8.5}.

To estimate the gain from changing $u$, write
\[
 \Phi(y)=\tau y^\tau\int_y^\infty \mathcal B(\lfloor x\rfloor)
                    x^{-\tau-1}\,dx .
\]
This function is locally absolutely continuous and, almost everywhere,
\[
 -\Phi'(y)=\frac{\tau}{y}\big(\mathcal B(\lfloor y\rfloor)-\Phi(y)\big)
 =\frac{\tau}{y}\big(\overline{\mathcal B}(\lfloor y\rfloor)
                      -\bar\Phi(y)\big)+O(Q/y^2)
\]
by~\eqref{eq:8.3}. Since $\rho$ is eventually zero, interchanging two finite sums gives
\[
 \overline{\mathcal B}(v)=\frac{\bar F(1)}{b_v}
 +\sum_{i\ge1}\frac{b_{\min(i,v)}}{b_v}
              \big(\rho(i)-\rho(i+1)\big).
\]
Every coefficient is nonincreasing in $v$.
Take $u\le y\le\sqrt{u^2+M_0}<u+1$. For $i\ge v_0$ we have
$\lfloor y\rfloor\le i+1$. The coefficient at $\lfloor y\rfloor$
is therefore at least $b_i/b_{i+1}=i/(i+2)\ge1/2$. On the event
$\lfloor yZ\rfloor\ge3i$, of probability at least $(u/(3i))^\tau$,
the coefficient at $\lfloor yZ\rfloor$ is at most
$b_i/b_{3i}=(i+1)/(3(3i+1))\le1/4$. The other differences and
the term $\bar F(1)$ contribute nonnegatively. Thus
\[
 \overline{\mathcal B}(\lfloor y\rfloor)-\bar\Phi(y)
 \ge \frac{\mathcal D(u)}{4\cdot3^\tau}.
\]
Integrating the derivative estimate gives
\[
 \Phi(u)-\Phi\big(\sqrt{u^2+M_0}\big)
 \ge \frac{\tau\mathcal D(u)}{8\cdot3^\tau}
       \log(1+M_0/u^2)-O(M_0Q/u^3).
\]
For $u^2\ge M_0$ this proves~\eqref{eq:8.6} with $c=\tau/(16\cdot3^\tau)$.
\end{proof}

\subsection{Summing over deletions}

\begin{proof}[Conclusion of the proof of Proposition~\ref{prop:2.2}]
For $j_0\le j\le N$ put
\[
 u_j=\sqrt{r^2+M_0(j-j_0)}
\]
with $M_0$ a large fixed constant. In passing from $j$ to $j+1$,
compare the two graphs at the same scale, then increase the scale on
the finer graph. With $u=u_j$, this gives
\[
 \begin{aligned}
 \Phi_j(u)-\Phi_{j+1}(u_{j+1})
 &=\big[\Phi_j(u)-\Phi_{j+1}(u)\big]\\
 &\quad+\big[\Phi_{j+1}(u)-\Phi_{j+1}(\sqrt{u^2+M_0})\big].
 \end{aligned}
\]

For the first bracket, multiply~\eqref{eq:7.6} by $w_v(u)/b_v$ and sum
over $\mathcal V_j=\{v\in\mathbb Z:a+1\le v\le m_j-a-1\}$.
There is no missing lower tail. The upper tail costs $O(Q(u/m_j)^\tau)$,
since $m_j-a\ge m_j/2$ and $\mathcal B_j(v),\mathcal B_{j+1}(v)=O(Q)$
on $v\ge\lfloor u\rfloor$. Apply~\eqref{eq:8.6} of Lemma~\ref{lem:8.1} to the second bracket.
Let $C_1$ be the coefficient of $E$ in the error in~\eqref{eq:7.6}
and $C_2$ the coefficient of $\mathcal D(u)/u^2$ in~\eqref{eq:8.5}.
Put $T=\mathcal D_{j+1}(u)/u^2$. Since the extended $E_{j+1}$ is
nonnegative, \eqref{eq:8.5} bounds the weighted error at the finer stage by
\[
 E^{\mathrm{av}}_{j+1}(u):=
 \sum_{v\in\mathcal V_j}\frac{w_v(u)}{b_v}E_{j+1}(v)
 \le C_2T+O_k(Q/u^3).
\]
Choose $cM_0\ge(C_1+1)C_2$. The two brackets together then give
\[
 \begin{aligned}
 -C_1 E^{\mathrm{av}}_{j+1}(u)+cM_0T
 &\ge E^{\mathrm{av}}_{j+1}(u)+\big[cM_0-(C_1+1)C_2\big]T-O_k(Q/u^3)\\
 &\ge E^{\mathrm{av}}_{j+1}(u)-O_k(Q/u^3).
 \end{aligned}
\]
Using $\sum_{v\in\mathcal V_j}w_v(u)v^\ell/b_v=O(u^{\ell-2})$
for $\ell=0,1,2$ in the other terms, we obtain
\begin{equation}\label{eq:8.9}
 \Phi_j(u_j)-\Phi_{j+1}(u_{j+1})
 \ge \tfrac12\sum_{v\in\mathcal V_j}\frac{w_v(u_j)}{b_v}
       \big[G_{j+1}(v)+E_{j+1}(v)\big]-R_j ,
\end{equation}
where we can take
\begin{equation}\label{eq:8.10}
 0\le R_j\le C_{k,M_0}\left(
 \frac1{u_j^2}+\frac Q{u_j^3}+\frac{QK_j}{u_j}
 +\frac{(a+1)Q\sqrt{K_j}}{m_{j+1}}+Q(u_j/m_j)^\tau
 \right).
\end{equation}

The remainders in~\eqref{eq:8.10} sum to $O(\log n)$. Indeed,
$\sum_{j=j_0}^{N-1}u_j^{-2}=O(\log n)$ and
$\sum_{j=j_0}^{N-1}u_j^{-3}=O_{M_0}(1/r)$. The two terms involving
$K_j$ together sum to
\[
 O_{d,D}\left(\frac{Q\log n}r+(a+1)Q\sqrt{\frac{\log n}r}\right)=o(1)
\]
by~\eqref{eq:5.2} and~\eqref{eq:8.1}. Since $m_j\ge j$ and
$u_j=O_{M_0}(r+\sqrt j)$, splitting at $r^2$ gives
\[
 \begin{aligned}
 \sum_{j=j_0}^{N-1}(u_j/m_j)^\tau
 &\le C_{M_0}\left(r^\tau\sum_{j\ge j_0}j^{-\tau}
                          +\sum_{j>r^2}j^{-\tau/2}\right)\\
 &=O_{M_0}\left(r^{3/2-\tau/2}+r^{2-\tau}\right).
 \end{aligned}
\]

Discarding the nonnegative sum in~\eqref{eq:8.9} and using
$\Phi_{j_0}(r)=O(\log n)$ gives $\Phi_j(u_j)=O(\log n)$ for $j_0\le j\le N$. For $j_0\le j<N$,
\[
 \frac{a+3u_j}{m_{j+1}^{3/4}}
 \le C_{M_0}(rj^{-3/4}+j^{-1/4})=O_{M_0}(r^{-1/8}).
\]
Each $2u_j\le v\le3u_j$ lies in $\mathcal V_j$ and satisfies
$a+v\le m_{j+1}^{3/4}$. As $u_{j+1}/u_j=1+o(1)$ uniformly, \eqref{eq:8.3} gives
\[
 \Phi_{j+1}(u_{j+1})\ge
 \Pp(\lfloor u_{j+1}Z\rfloor\le v)\overline{\mathcal B}_{j+1}(v)
 \ge \tfrac12\,\overline{\mathcal B}_{j+1}(v).
\]
Thus $g_{j+1}(v)\le t_{j+1}(v)\le v\overline{\mathcal B}_{j+1}(v)
=O(v\log n)=o(vQ)$. Apply Lemma~\ref{lem:6.1} with $C=C_{j+1,v}$ and
$b=a+v\ge r\ge n^\alpha$ and $c_0=\alpha$.
The Fourier bound in Lemma~\ref{lem:5.3} holds uniformly on this
range. By~\eqref{eq:7.3} in Lemma~\ref{lem:7.1},
\[
                 G_{j+1}(v)+E_{j+1}(v)\ge \eta\log n .
\]
For $u\ge4$, the event $9/4\le Z\le11/4$ puts $\lfloor uZ\rfloor$
in $[2u,3u]$, where $b_v\le6u^2$. Hence
\[
 \sum_{2u\le v\le 3u}\frac{w_v(u)}{b_v}
 \ge \frac{(4/9)^\tau-(4/11)^\tau}{6u^2}.
\]
The positive terms in~\eqref{eq:8.9} sum to $\Omega((\log n)^2)$, since
\[
 \sum_{j=j_0}^{N-1}\frac1{u_j^2}
 \ge\frac1{M_0}\log\left(1+\frac{M_0(N-j_0)}{r^2}\right)
 =\frac{\beta-2\alpha}{M_0}\log n+O(1)
\]
and $\beta>2\alpha$.
On the other hand, telescoping bounds their sum by
$\Phi_{j_0}(r)+\sum_{j=j_0}^{N-1}R_j=O(\log n)$, since
$\Phi_N(u_N)\ge0$. This contradiction proves
Proposition~\ref{prop:2.2} and hence Theorem~\ref{thm:1.1}.
\end{proof}

\appendix

\section{Local counts and the asymptotic expansion}\label{sec:local}

The columns indexed by $S$ depend only on the edges incident to $S$.
In particular, even when two exterior vertices are both neighbors
of $S$, the edge between them plays no role in any rank test on $S$.

\subsection{The edges incident to a given set}\label{sub:patterns}
A pattern $F$ is a simple graph on two ordered sets of sizes
$h=h(F)$ and $w=w(F)$, both fixed independently of $n$.
Each vertex of the first set has degree $d$. The second is independent and its vertices
have degrees in $[1,d]$. To realize $F$, identify the first set with
$S$ and the second with the exterior neighborhood $T$ of $S$, each
in increasing label order. The edges incident to $S$ must then be
exactly those of $F$. Edges within $T$ are unrestricted.
Let $f_i$ denote the degrees in $F$, extended by zero outside
$S\cup T$, and write $e$ for the number of edges inside $S$. The
number of recorded edges is $m=dh-e$.

Let $s(\mathbf x)$ be the simplicity probability for a pairing with
degree sequence $\mathbf x$ and put $\mathbf d=(d,\ldots,d)$.
The expected number of sets $S$ realizing the ordered pattern $F$ is
\begin{equation}\label{eq:pattern}
 N_F(n)=\binom nh\binom{n-h}{w}
 \frac{\prod_{i\in S\cup T}(d)_{f_i}}
      {\prod_{\nu=1}^{m}(dn-2\nu+1)}
 \frac{s(\mathbf d-\mathbf f)}{s(\mathbf d)} .
\end{equation}
Choosing the two sets fixes their order by increasing labels. At vertex $i$ the incident edges can be assigned
to ports in $(d)_{f_i}$ ways. Once these pairs are prescribed, all
ports in $S$ are used, so no remaining pair can repeat an edge of $F$.
This proves~\eqref{eq:pattern} after conditioning on simplicity.
Each realization determines $T$ uniquely.

If $N_1(S)=\varnothing$, then every $i\in T$ has $f_i\ge2$. In this
case~\eqref{eq:2.1} gives
\begin{equation}\label{eq:weight}
 N_F(n)\sim\frac{\prod_{i\in S\cup T}(d)_{f_i}}{h!\,w!\,d^m}
             n^{h+w-m},\qquad
 h+w-m=-\frac{h(d-2)}2-\frac12\sum_{i\in T}(f_i-2).
\end{equation}
Each exterior vertex of degree greater than two in $F$
lowers the order of the count.

\begin{proof}[Proof of Theorem~\ref{thm:1.3}]
To count the circuits in~\eqref{eq:circuits}, restrict the columns
indexed by $S$ to the rows in $S\cup T$. All other rows vanish.
The set $S$ is a circuit if and only if this $(h+w)\times h$ matrix
has rank $h-1$ and retains that rank on deletion of any one column.
For a fixed even $h$, summing~\eqref{eq:weight} over the finitely many
patterns passing the rank test gives
\[
 \E Y_h=(\kappa_{d,h}+o(1))n^{-h(d-2)/2},\qquad
 \kappa_{d,h}=
 \sideset{}{'}\sum_F
 \frac{(d!)^h[d(d-1)]^w}{h!\,w!\,d^m}.
\]
The sum runs over all ordered patterns passing the rank test with
$f_i=2$ for every exterior vertex. For a positive contribution,
take a connected $d$-regular bipartite multigraph on $S$. For $h\ge4$
one can use an even cycle and $d-2$ copies of a perfect matching
of the cycle. For $h=2$ take $d$ parallel edges. Subdivide every edge
once, with a different new vertex for each subdivision. The resulting
pattern is simple. The left panel of Figure~\ref{fig:four} shows this
construction for $h=4$ and $d=3$. Each new row forces the values at the two original
endpoints to be opposites. Connectivity and bipartiteness leave a
one-dimensional kernel spanned by the alternating sign vector.

The error in~\eqref{eq:circuits} and the tail in
Theorem~\ref{thm:1.1} with $L=h$ are both
$O_{d,h}(n^{-\lceil(h+1)(d-2)/2\rceil})=o(n^{-h(d-2)/2})$.
\end{proof}

\subsection{Ratios of simplicity probabilities}\label{sub:ratios}
The limit~\eqref{eq:2.1} suffices for the leading weight of each
pattern. To go further, we compute the ratio in~\eqref{eq:pattern}
by comparing two ways to determine the probability of a single edge.

Consider degree sequences $\mathbf x=(x_1,\ldots,x_n)$ in which a
fixed finite list of entries belongs to $\{0,\ldots,d-1\}$ and all
other entries equal $d$. Write $M=\sum_i x_i=dn-\Delta$ and assume
$M$ is even. By~\eqref{eq:2.1}, $s(\mathbf x)$ is bounded away from
zero for all large $n$. For distinct $i,j$ let $t_{\mathbf x}(i,j)$
be their adjacency probability in a uniform simple graph with these
degrees. If $x_i x_j>0$, put
\[
 \mathbf x^{ij}=\mathbf x-\mathbf e_i-\mathbf e_j,\qquad
 R_{\mathbf x}(i,j)=s(\mathbf x^{ij})/s(\mathbf x).
\]

\begin{lemma}\label{lem:ratios}
For fixed exceptional degrees and fixed positive endpoint degrees,
$R_{\mathbf x}(i,j)$ has an expansion in integer powers of $1/n$
to every fixed order, with rational coefficients. In particular,
\begin{equation}\label{eq:ratio-first}
 R_{\mathbf x}(i,j)
  =1+\frac{x_i+x_j-d-1}{n}+O(n^{-2}).
\end{equation}
\end{lemma}

\begin{proof}
If a simple pairing contains the edge $ij$, the ports realizing it
are unique. After prescribing them we need a simple residual pairing
without the edge $ij$. In pairing notation the edge-deletion identity
of Liebenau and Wormald~\cite[Lemma~2.2]{LW24} thus reads
\begin{equation}\label{eq:edge}
 t_{\mathbf x}(i,j)=\frac{x_i x_j}{M-1}R_{\mathbf x}(i,j)
                         \big(1-t_{\mathbf x^{ij}}(i,j)\big).
\end{equation}
We set $t_{\mathbf x}(i,j)=0$ when either endpoint has degree zero.

There is a second identity when $x_j=d$. Let $B=\{z:x_z<d\}$. By
symmetry all possible neighbors of $i$ outside $B$ have the same
edge probability. Summing the row at $i$ gives
\begin{equation}\label{eq:row}
 t_{\mathbf x}(i,j)=
 \frac{x_i-\sum_{z\in B\setminus\{i\}} t_{\mathbf x}(i,z)}
      {n-|B|-\mathbf1_{\{i\notin B\}}}.
\end{equation}
The sum in the numerator has bounded length. Division by the
denominator therefore gains one power of $1/n$ in the error.

We induct on the order $r$ of the expansion, with remainder
$o(n^{-r})$, proving each step for every fixed list of exceptional
degrees. At order zero all ratios are $1+o(1)$ by~\eqref{eq:2.1}.
Suppose they are known through order $r$. Iterating~\eqref{eq:edge} until
an endpoint has degree zero takes at most $d$ steps and gives every
$t_{\mathbf x}(i,j)$ through order $r+1$. When $x_j=d$,
\eqref{eq:row} now gives it through order $r+2$. Solving for the
ratio,
\[
 R_{\mathbf x}(i,j)=
 \frac{(M-1)t_{\mathbf x}(i,j)}
      {x_i d\big(1-t_{\mathbf x^{ij}}(i,j)\big)},
\]
gives the ratio through order $r+1$. Indeed $M-1=O(n)$ costs
one order in the numerator, and the last factor in the denominator
is $1+O(n^{-1})$, known through order $r+1$.

For arbitrary positive endpoint degrees take two further vertices
$a,b$ of degree $d$. Lowering the degrees at $i,j,a,b$ in two orders
gives
\begin{equation}\label{eq:twopaths}
 R_{\mathbf x}(i,j)=
 \frac{R_{\mathbf x}(i,a)R_{\mathbf x^{ia}}(j,b)}
      {R_{\mathbf x^{ij}}(a,b)} .
\end{equation}
Each ratio on the right has a full-degree endpoint. This completes
the induction. At any fixed order only finitely many lists are used
for a given input, and all operations preserve rationality. Expanding
one order further allows an $O(n^{-r-1})$ remainder at order $r$.

For the first correction, \eqref{eq:edge} gives
$t_{\mathbf x}(i,z)=x_ix_z/(dn)+O(n^{-2})$. If $x_j=d$, use
$\sum_{z\in B\setminus\{i\}}x_z=d|B|-\Delta-x_i\mathbf1_{\{i\in B\}}$
in~\eqref{eq:row} to obtain
\[
 t_{\mathbf x}(i,j)=\frac{x_i}{n}
       \left(1+\frac{\Delta+x_i}{dn}+O(n^{-2})\right).
\]
Substitution in~\eqref{eq:edge} yields
\[
 R_{\mathbf x}(i,j)
 =1+\frac{-(\Delta+1)+(\Delta+x_i)+(x_i-1)(d-1)}{dn}
      +O(n^{-2})
 =1+\frac{x_i-1}{n}+O(n^{-2}).
\]
Equation~\eqref{eq:twopaths} gives~\eqref{eq:ratio-first}.
\end{proof}

Starting from $\mathbf d$, lower the endpoint degrees along each
edge of $F$ in turn. Multiplying the ratios in~\eqref{eq:ratio-first}
gives
\begin{equation}\label{eq:pattern-ratio}
 \frac{s(\mathbf d-\mathbf f)}{s(\mathbf d)}
 =1+\frac{m(d-1)-\sum_i\binom{f_i}{2}}{n}+O_{d,F}(n^{-2}).
\end{equation}
Each edge initially contributes $d-1$ to the numerator of
the correction. At vertex $i$ the successive deductions are
$0,1,\ldots,f_i-1$. The same product, using Lemma~\ref{lem:ratios}
to higher order, computes the ratio in~\eqref{eq:pattern} to any
prescribed precision.

\subsection{Inclusion--exclusion by the union of the supports}
\begin{proof}[Proof of the expansion in Theorem~\ref{thm:1.4}]
Fix $H\ge d-2$ and put $L=\lfloor 2H/(d-2)\rfloor$. Since
$(L+1)(d-2)/2>H$, Theorem~\ref{thm:1.1} gives
\[
 \Pp(\det A=0)=\Pp\{\ell(A)\le L\}+O_{d,H}(n^{-H-1}).
\]
A graph with two disjoint twin pairs contributes at least twice
to the sum of the short circuit indicators. We group the corrections by
the union of the columns involved.

Let $D(S)$ indicate that the columns in $S$ are dependent, with
$D(\varnothing)=0$. Put
\[
 \omega(S)=\sum_{T\subseteq S}(-1)^{|S|-|T|}D(T),\qquad
 D(S)=\sum_{T\subseteq S}\omega(T).
\]
The second identity is M\"obius inversion on subsets. If some $i\in S$ lies
in no circuit contained in $S$, then $D(T)=D(T\cup\{i\})$ for all
$T\subseteq S\setminus\{i\}$. Pairing these terms gives $\omega(S)=0$.
Thus every set with nonzero weight is a union of circuits and has
no singleton row.

Let $U$ be the union of all circuits of size at most $L$. If $|U|\le L$,
\[
 \sum_{|S|\le L}\omega(S)=\sum_{S\subseteq U}\omega(S)
 =D(U)=\mathbf1_{\{\ell(A)\le L\}}.
\]
If $|U|>L$, start from any $S$ in the left sum with nonzero weight
and adjoin circuits of size at most $L$ until the union first exceeds
$L$ vertices. The resulting set $W$ has $L<|W|\le 2L$ and
$N_1(W)=\varnothing$. Starting with the empty set gives such a $W$
as well. Each $W$ contains at most $2^{2L}$ possible starting sets
and $|\omega(S)|\le 2^L$. Consequently, on every graph,
\[
 \left|\mathbf1_{\{\ell(A)\le L\}}-\sum_{|S|\le L}\omega(S)\right|
 \le (1+2^{3L})\sum_{L<|W|\le2L}\mathbf1_{\{N_1(W)=\varnothing\}} .
\]
The expectation on the right is $O_{d,H}(n^{-H-1})$ by
Lemma~\ref{lem:2.1}.

For each pattern $F$ in Appendix~\ref{sub:patterns}, the ranks of subsets of
its recorded columns determine $\omega_F$. Taking expectations
and using~\eqref{eq:pattern} gives
\begin{equation}\label{eq:finite}
 \Pp(\det A=0)=
 \sum_{F:\,2\le h(F)\le L}\omega_F N_F(n)
       +O_{d,H}(n^{-H-1}).
\end{equation}
The sum runs over ordered patterns, with $0\le w(F)\le d\,h(F)$.
For $\omega_F\ne0$, \eqref{eq:weight} gives $h+w-m\le 2-d$.
All factors in~\eqref{eq:pattern} apart from the simplicity ratio
are rational functions of $n$ over $\mathbb Q$. Applying
Lemma~\ref{lem:ratios} to the remaining factor gives~\eqref{eq:1.4}.
Uniqueness of asymptotic coefficients makes the answers for different
$H$ consistent.
\end{proof}

\subsection{The second coefficient}
\begin{proof}[Proof of the coefficient formulas in Theorem~\ref{thm:1.4}]
The leading coefficient is $a_d$ by~\eqref{eq:1.1}. For $F=K_{2,d}$
the numerator of the correction in~\eqref{eq:pattern-ratio} is
$2d(d-1)-2\binom d2-d=d(d-2)$, so
\[
 \E Y_2=\frac{(n)_{d+2}}{2d!}
 \frac{(d!)^2[d(d-1)]^d}{\prod_{\nu=1}^{2d}(dn-2\nu+1)}
 \left(1+\frac{d(d-2)}n+O_d(n^{-2})\right).
\]
The falling factorial contributes $-\binom{d+2}2$ to the relative
coefficient of $1/n$, and the reciprocal product contributes
$\sum_{\nu=1}^{2d}(2\nu-1)/d=4d$. Hence
\begin{equation}\label{eq:single}
 \E Y_2=a_d n^{2-d}
       \left(1+\frac{(d-1)(d+2)}{2n}+O_d(n^{-2})\right).
\end{equation}

Take $H=d-1$ in~\eqref{eq:finite}. The two-sets contribute~\eqref{eq:single},
one unit per twin pair. By Section~\ref{sec:2} there are no three-column
circuits, so a three-set of nonzero weight must be covered by twin
pairs. All three vertices then have the same $d$ neighbors. Counting
$K_{3,d}$ bounds the contribution of pairs sharing a vertex by
$O_d(n^{3-2d})=o(n^{1-d})$. This settles $d\ge4$, since
$\lfloor 2(d-1)/(d-2)\rfloor\le3$.

For $d=3$ the cutoff is four. Each four-column circuit has weight one.
An exterior vertex has degree three, so the count in Section~\ref{sec:2}
exhausts these circuits. By~\eqref{eq:pattern-ratio}, each leading term
has relative error $O(n^{-1})$, giving $\E Y_4=80/(9n^2)+O(n^{-3})$.

Every other four-set of nonzero weight is covered by twin pairs.
At most three vertices share a neighbor, so the four vertices form two
disjoint twin pairs. All four triples and exactly two pairs are dependent,
giving weight $1-4+2=-1$.

There are either zero or four edges between the pairs, leaving $t=3$
or $t=1$ common exterior neighbors per pair. The exterior sets are
disjoint by the degree bound. With three ways to pair the vertices,
\eqref{eq:pattern} and~\eqref{eq:pattern-ratio} give the expected number
of these four-sets as
\[
 \begin{aligned}
 &3\binom n4\sum_{t\in\{3,1\}}\frac{(n-4)_{2t}}{(t!)^2}
   \frac{(3!)^4\,6^{2t}}{(3n)^{6+2t}}+O(n^{-3})\\
 &\qquad=\left(\frac{32}{81}+\frac{72}{81}\right)n^{-2}+O(n^{-3}).
 \end{aligned}
\]
By~\eqref{eq:single}, $\E Y_2=8/(9n)+40/(9n^2)+O(n^{-3})$.
Collecting the terms in~\eqref{eq:finite} gives
\[
 c_2(3)=\frac{40}{9}-\frac{104}{81}+\frac{80}{9}=\frac{976}{81}.
\]
By~\eqref{eq:circuits} and Theorem~\ref{thm:1.1} with $h=L=4$,
the probability of singularity without twins differs from $\E Y_4$
by $O(n^{-3})$. Subtraction gives
\[
 \Pp(\mathcal T)=\frac{8}{9n}+\frac{256}{81n^2}+O(n^{-3}).
 \qedhere
\]
\end{proof}

\end{document}